\documentclass[11pt,reqno]{amsart}
\usepackage[T1]{fontenc}
\usepackage[utf8]{inputenc}
\usepackage{lmodern,amsmath,amssymb,amsthm,mathtools}
\usepackage[a4paper,margin=28mm]{geometry}
\usepackage{microtype,booktabs}
\usepackage[hidelinks]{hyperref}
\usepackage[nameinlink,noabbrev]{cleveref}

\usepackage{etoolbox}
\makeatletter
\patchcmd{\@setauthors}{\MakeUppercase}{}{}{}
\patchcmd{\@settitle}{\uppercasenonmath\@title}{}{}{}
\patchcmd{\section}{\scshape}{}{}{}  
\patchcmd{\subsection}{\scshape}{}{}{}
\patchcmd{\subsubsection}{\scshape}{}{}{}
\patchcmd{\abstract}{\scshape}{}{}{}  
\makeatother

\usepackage{mathrsfs}
\usepackage{amsmath,amssymb}
\usepackage{amsthm}
\newtheorem{theorem}{Theorem}[section]
\newtheorem{lemma}[theorem]{Lemma}
\newtheorem{proposition}[theorem]{Proposition}

\theoremstyle{remark}

\numberwithin{equation}{section}
\allowdisplaybreaks[2]
\newcommand{\C}{\mathcal C}
\newcommand{\R}{\mathcal R}
\newcommand{\Q}{\mathcal Q}
\newcommand{\Pp}{\mathcal P}
\newcommand{\G}{\mathcal G}
\newcommand{\N}{\mathcal N}
\newcommand{\CS}{\operatorname{CS}}
\newcommand{\tw}{\operatorname{tw}}
\newcommand{\eg}{\operatorname{eg}}
\newcommand{\bdim}{\operatorname{bdim}}
\newcommand{\Grid}{\operatorname{Grid}}
\newcommand{\Comp}{\operatorname{Comp}}
\newcommand{\dom}{\operatorname{dom}}

\newcommand{\id}{\operatorname{id}}
\newcommand{\BS}{\mathrm{BS}}

\title[Soficity of Minor-Excluded Unimodular Random Graphs]{\large \bf Soficity of Minor-Excluded Unimodular Random Graphs\footnote{The research is supported partially by CNNSF (Nos.\,12671180,\,\,12171410), and by
the 111 Project (No.\,D23017) and Program for Science and Technology Innovative Research Team in Higher Educational Institutions of Hunan Province of China.}}

\author[]{Kainan Xiang$^a$, Lang Zou$^b$\\
\smallskip
\footnotesize{$^a$Hunan Key Laboratory for Computation and Simulation in Science and Engineering \&\\
   Key Laboratory of Intelligent Computing and Information Processing of Ministry of Education \&\\
   National Center for Applied Mathematics in Hunan \& \\
   School of Mathematics and Computational Science, Xiangtan University\\
   Xiangtan City 411105, Hunan Province, P. R. China\\
   $^b$School of Artificial Intelligence and Statistics, Xiangtan University\\
   Xiangtan City 411105, Hunan Province, P. R. China}\\
\footnotesize{Emails:\ \ kainan.xiang@xtu.edu.cn (Xiang)\ \ \ \ langzou@xtu.edu.cn (Zou)}}
\InputIfFileExists{author_information.tex}{}{}
\date{}

\begin{document}

\begin{abstract}{}
We prove a clique-sum transfer principle for sofic measured equivalence relations: If a minor-closed class of finite graphs with bounded clique number has the soficity property for its countable graphings, then so does its clique-sum closure. 
Then by this, we verify that for any locally countable Borel graph $\G$ on a standard Borel space $X$ with a connectedness relation $\R_{\G}$, and any $\sigma$-finite invariant measure $\mu$ for $\R_{\G}$, $(X,\mu,\R_{\G})$ is sofic
when each component of $\G$ excludes a fixed finite graph $H$ as a minor. Finally, as an application, we obtain that any unimodular random rooted graph $(G,o)$ excluding almost surely a fixed finite minor $H$ is strongly sofic: 
\begin{enumerate}
\item[]For any Polish space of vertex and edge labels, every unimodular rooted network\\ on $(G,o)$ is a Benjamini-Schramm (local weak) limit of finite networks. 
\end{enumerate}
This, by taking constant labels, confirms Conjecture~1.6 in O. Sol\'e-Pi [(2025), Minor-excluded graphs and soficity, \href{https://arxiv.org/abs/2508.06731v2}{arXiv:2508.06731v2}]
that $(G,o)$ is sofic.\\

\vskip 2mm


\end{abstract}
\maketitle
\pagestyle{plain}

\section{\bf Introduction and main results}
A connected locally finite random rooted graph $(G,o)$ is unimodular if the following mass transport principle (MTP) holds: For any transport $f$ on $(G,o)$ (a nonnegative measurable function $f$ of a doubly rooted graph),
\[
 \mathbb E\sum_{v\in V(G)}f(G,o,v)
 =\mathbb E\sum_{v\in V(G)}f(G,v,o).
\]
Here $V(G)$ and $E(G)$ are respectively the vertex and edge sets of $G,$ and a connected locally finite (resp.\,\,doubly) rooted graph is viewed as its (resp.\,\,doubly) rooted isomorphism class. The MTP was introduced  to study percolation by H\"{a}ggstr\"{o}m (1997) \cite{Hag1997}, and then developed by \cite{Be-Ly-Pe-Sc1999,Be-Sc2001b,Al-St2004,AL2007}. Say random rooted graph $(G,o)$ is sofic if it is the Benjamini-Schramm limit (local weak limit)
of a finite graph sequence $\{G_n\}_{n\ge 1}$: For any $r\in\mathbb{N}=\{1,2,\ldots\}$ and any finite rooted graph $(F,\rho)$ with radius $\le r,$ with each $o_n$ being a uniform vertex of $G_n$ and each $B_r(G_n,o_n)$ (resp.\,\,$B_r(G,o)$)
the closed ball centered at $o_n$ (resp.\,\,$o$) of radius $r$ in $G_n$ (resp.\,\,$G$),
\begin{eqnarray*}
&&\lim\limits_{n\rightarrow\infty}\mathbb{P}[B_r(G_n,o_n)\ \text{is rooted-isomorphic to}\ (F,\rho)]\\
&&\ \ \ \ =\mathbb{P}[B_r(G,o)\ \text{is rooted-isomorphic to}\ (F,\rho)].
\end{eqnarray*}
In this setting, write it as $(G_n,o_n)\xrightarrow{\BS}(G,o)$. The limit was introduced in Benjamini and Schramm (2001) \cite{Be-Sc2001b}, and extended to rooted networks (graphs with vertex and edge labels) by Aldous and Lyons (2007) \cite{AL2007}.
The unimodularity (MTP) is necessary for soficity; and conversely the famous Aldous-Lyons conjecture \cite[Question 10.1]{AL2007}, named by Lov\'{a}sz (2009) \cite[Conjecture 7.2 (Aldous-Lyons)]{Lo2009}, asks 
$$\text{whether any unimodular random rooted graph (network) is sofic.}$$ 

In 2024-2025, Bowen, Chapman, Lubotzky and Vidick (2024) \cite{BCLV2024}, and Bowen, Chapman and Vidick (2025) \cite{BCV2025} answered negatively Aldous–Lyons conjecture in the setting of Schreier coset graphs for free groups. Note that in this setting, the conjecture is equivalent to that every invariant random subgroup of the free group is co-sofic (see T. Gelander (2018) \cite{Gel2018}). 
It is therefore naturally fundamental and important to seek geometric conditions under which 
Aldous-Lyons conjecture is true. 

Recall that for any graph $G$ and any finite graph $H$, say $H$ is a minor of $G$, denoted by $H \preccurlyeq G$, if $H$ can be obtained from a finite subgraph of $G$ by a sequence of vertex deletions, edge deletions and contractions. 
Write $H\not\preccurlyeq G$ for that $G$ does not have $H$ as a minor; and in this case, call $G$ $H$-minor-free or $H$-minor-excluded. Clearly trees are precisely those triangle-minor-excluded connected graphs. The graph minor theory,
which began to develop in the 1980s, plays a central role in structural graph theory and computer science (\cite[Chapter 12]{Diestel2017}). 

Sol\'e-Pi (2025) \cite{Sole2025} proved soficity for one-ended unimodular random rooted graphs excluding a fixed finite
minor \cite[Theorem~1.2]{Sole2025}, and treeability and hence soficity under quasi-transitivity and exclusion
of a fixed countable minor \cite[Theorem~1.3]{Sole2025}. His Conjecture~1.6 asks whether any unimodular random rooted graph excluding a fixed finite minor is sofic. Ishikura (2026) \cite[Theorem 1.1]{Ishi2026} subsequently proved soficity for all unimodular random planar graphs. In this paper, we prove the conjecture in its labelled form (Theorem \ref{thm:main}) by applying a measured connectedness relation statement specified in Theorem \ref{thm:measured} to a rerooting graphing.

Let $\mathbb X$ be a Polish space endowed with a compatible complete metric. An $\mathbb X$-labelled network $(G,o,m)$ consists of a locally finite rooted graph $(G,o)$ and a labelling $m:\,V(G)\sqcup E(G)\to\mathbb X$. Say random $\mathbb X$-labelled connected network $(G,o,m)$ is unimodular 
if the MTP holds for any transport $f$ on $(G,o,m)$ (a nonnegative measurable function $f$ of doubly rooted $\mathbb X$-labelled connected networks). Let 
$$
\mathscr{G}_{*}=\{\mbox{rooted-isomorphism class of a connected locally finite rooted $\mathbb{X}$-labelled network}\}.
$$
Define a metric on $\mathscr{G}_{*}$ as follows:
$${\rm dist}((G_1,o_1,m_1),(G_2,o_2,m_2))=1/(1+\alpha);$$
where 
\begin{eqnarray*}
&&\alpha =\sup\Bigl\{r>0:\ \exists\ \mbox{a rooted-isomorphism between}\ B_{\lfloor r\rfloor}(G_1,o_1)\ \mbox{and}\  B_{\lfloor r\rfloor}(G_2,o_2)\\
&&\ \ \ \ \ \ \ \ \ \ \ \ \ \ \ \ \mbox{such that each pair of corresponding labels has distance}\ \leq 1/r\Bigr\},
\end{eqnarray*}
and $\lfloor r\rfloor$ is the biggest integer no more than $r.$ Note $\left(\mathscr{G}_{*},{\rm dist}\right)$ is a Polish space. 
For any $\mathbb{X}$-labelled network $(G,o,m)$ (may be disconnected), let $G(x)$ be the connected component of $x$ in $G$ and $(G(x),x,m)$ its induced subnetwork rooted at $x$ by $G(x)$ for any $x\in V(G).$
Assume that for any $n\in\mathbb{N},$ $(G_n,m_n)$ is a finite $\mathbb{X}$-labelled network and $o_n$ its uniform random vertex. Call that networks $(G_n,m_n)$ converges to a connected random network $(G,o,m)$ in the Benjamini-Schramm (local weak) limit sense, denoted by 
$(G_n,o_n,m_n)\xrightarrow{\BS}(G,o,m),$
if random variables $(G_n(o_n),o_n,m_n)$ converges in distribution to $(G,o,m)$ on Polish space $(\mathscr{G}_*,{\rm dist});$ and in this case, $(G,o,m)$ is sofic. See \cite{AL2007} for more information. 
And say $(G,o)$ is \emph{strongly sofic} \cite[Section~3.3]{Sole2025} if for any Polish space $\mathbb{X}$ and any unimodular $\mathbb{X}$-labelling $m$ of $(G,o)$, network $(G,o,m)$ is sofic. Note Sol\'e-Pi (2025) \cite{Sole2025} obtained strong soficity in the aforementioned two cases.

\begin{theorem}[Strong soficity]\label{thm:main}
Let $H$ be a finite graph and $(G,o)$ a unimodular random rooted graph.
If $H\not\preccurlyeq G$ almost surely, then $(G,o)$ is strongly sofic. Namely for any Polish space $\mathbb X$ and any unimodular $\mathbb X$-labelling $m$ of $(G,o)$, there exist finite $\mathbb X$-labelled networks $(G_n,m_n)$ with uniform roots $o_n$ such that
\[
 (G_n,o_n,m_n)\xrightarrow{\BS}(G,o,m).
\]
\end{theorem}

Taking $\mathbb X$ to be a singleton recovers the unlabelled assertion of \cite[Conjecture~1.6]{Sole2025}.

\begin{theorem}\label{thm:measured}
Let $\G$ be a locally countable Borel graph on a standard Borel space $X$, and $\mu$ a $\sigma$-finite invariant measure for its connectedness relation $\R_{\G}$. If every component excludes a fixed finite graph $H$ as a minor, then $(X,\mu,\R_{\G})$ is sofic.
\end{theorem}

The difficulty in applying graph minor structure theory here is measurability. A tree decomposition exists for each individual minor-excluded graph, but this does not give a Borel choice of decompositions on an equivalence relation. In particular, choosing an individual root or a surface embedding in each component is not available in general. 

The following transfer Theorem \ref{thm:transfer} separates the finite structural problem from the measured one, and is used to prove Theorem \ref{thm:measured}. To continue, note notations and preliminaries in Section~\ref{sec:prelim}, 
for a class $\C$ of finite graphs, write $\CS(\C)$ for the class of finite graphs admitting a tree decomposition whose torsos belong to $\C$, and set
\[
 \C^\omega=\{G:\ G\text{ is countable and }F\in\C
                  \text{ for every finite subgraph }F\subseteq G\}.
\]
The torso on a bag is the graph induced by that bag with every adhesion completed to a clique. For minor-closed $\C$, the class $\CS(\C)$ is the usual clique-sum closure (allowing edge deletions). All graphs considered are simple.

\begin{theorem}[Clique-sum transfer]\label{thm:transfer}
Let $\C$ be a minor-closed class of finite graphs of bounded clique number. Assume that every locally finite Borel graph with components in $\C^\omega$ generates a sofic equivalence relation for every invariant probability measure. Then the same holds for $\CS(\C)^\omega$. Both statements extend to locally countable Borel graphs with invariant $\sigma$-finite measures.
\end{theorem}

Here is the idea of the transfer. Fix an $a\in\mathbb{N}$ bounding the sizes of cliques in $\C$. Rather than selecting the structural decomposition, we use a canonical decomposition distinguishing profiles of order $a+1$. The profiles are specified by finite terminal sets robust under the deletion of at most $a$ vertices. A bag which contains no such terminal set has bounded treewidth: otherwise a large grid minor in its torso supplies one. All terminal sets contained in the same bag specify the same profile. If disjoint connected sets each contain a witness for that profile, then every finite subgraph of their quotient is a minor of a single \emph{finite} structural torso.
This last assertion is the localization lemma in Section~\ref{sec:loc}. It allows the use of arbitrary finite decompositions without any measurable selection of them.

To apply the transfer theorem, we use Thilikos-Wiederrecht's formulation of the graph minor structure theorem, namely the qualitative version of Thilikos and Wiederrecht (2026) \cite[Theorem~1.1]{TW2026}. Its factor classes consist of graphs $F$ having a vertex set $U$ of bounded rooted-grid bidimensionality such that $F-U$ has bounded Euler genus. Section~\ref{sec:factors} proves that these classes satisfy the soficity hypothesis of Theorem~\ref{thm:transfer}. The proof uses the set of vertices lying in small connected nonplanar subgraphs, which is defined intrinsically, without choosing $U$ or an embedding.\\

\noindent{\bf Previous positive answers of Aldous-Lyons (AL) conjecture.}

{\bf (i)} According to Bowen (2003) \cite[Theorem 3.4]{Bo2003}, for any $d\geq 2$, AL conjecture holds for invariant networks on the $d$-regular tree (although $d$ is assumed to be even in the paper, the proof applies to all $d$). Elek (2010) \cite{El2010}, using an idea from the study of circle packings in the hyperbolic plane by \cite{Bo2003}, proved that the conjecture holds for unimodular random trees with bounded degrees; Elek and Lippner (2010) \cite{EL2010} extended this conclusion to the treeable network situation. Then Benjamini, Lyons and Schramm (2015) \cite{Be-Ly-Sc2015} used invariant percolation to reprove a result of \cite{El2010,EL2010}: AL conjecture holds for unimodular random networks supported on trees. 

{\bf (ii)} AL conjecture holds for hyperfinite unimodular random networks. See Schramm (2008) \cite[Theorem 1.2]{Sc2008}, Aldous and Lyons (2007) \cite[Theorem 8.5(iv)]{AL2007}, and  Angel, Hutchcroft, Nachmias and Ray (2018) \cite[Corollary 3.5]{An-Hu2018}. Ergodic two-ended unimodular random graphs with bounded average degree (\cite[Proposition 3.7]{An-Hu2018}), unimodular random graphs with polynomial growth are hyperfinite. 

{\bf (iii)} Angel, Hutchcroft, Nachmias and Ray (2018) \cite{An-Hu2018} proved AL conjecture for simply connected unimodular random maps. 
Budzinski and Louf (2021) \cite{Bu-Lo2021} verified the conjecture for a class of planar random hyperbolic triangulations. Benjamini and Tim\'{a}r (2021) \cite{Be-Ti2021}, Tim\'{a}r (2023) \cite{Ti2023} showed the conjecture for unimodular random one-ended planar graphs. Then Jard\'on-S\'anchez (2023) \cite{Jardon2023} confirmed the conjecture for a broader class of random planar graphs; and thoroughly, Ishikura (2026) \cite{Ishi2026} proved the conjecture for all unimodular random planar graphs.

{\bf (iv)} Remarkably, Sol\'e-Pi (2025) \cite[Theorems~1.2-1.3]{Sole2025} proved that AL conjecture holds for one-ended unimodular random graphs excluding a fixed finite minor and quasi-transitive unimodular random graphs excluding a fixed countable minor. 
Indeed, he obtained strong soficity in the mentioned two cases. By Wagner's criterion, a locally finite connected graph $G$ is planar iff $G$ does not contain either the complete graph $K_5$ or the complete bipartite graph $K_{3,3}$ as a minor. So the main result of Ishikura (2026) \cite{Ishi2026} can be rephrased as that AL conjecture is true for unimodular random graphs excluding $K_5$ and $K_{3,3}$ minors (Note the one-ended assumption in \cite[Theorem~1.2]{Sole2025} is removed).\\


\noindent{\bf The finite approximation of mathematical structures.} Note that there are a large number of various giant discrete structures (network/graph structures) in information and computer sciences, statistical physics, biology etc. Motivations for developing a limit theory of large discrete structures come from studying the asymptotic behaviour of giant discrete structures, the ``similarity'' and ``proximity'' among various giant discrete structures, and probabilistic models on limit discrete structures, and subgraph densities in extremal combinatorics. The graph/network limit can be regarded as a kind of finite approximations to infinite mathematical structures. AL conjecture is one of the most important problems in the sparse graph/network limit theory. Since the seminal works of Benjamini and Schramm (2001) \cite{Be-Sc2001b}, Aldous and Steele (2004) \cite{Al-St2004}, and Aldous and Lyons (2007) \cite{AL2007}, the sparse graph/network limit theory has become greatly important among probability theory, graph theory (combinatorics) and theoretical computer science. See Bordenave (2026) \cite{Bor2026} and van der Hofstad (2026) \cite{Hof2026} for some important topics on the sparse graph limits.  
Lov\'{a}sz (2012) \cite{Lo2012} is a very good reference on the dense (and sparse) graph limits. For the dense (and intermediate) graph limit, also refer to Szegedy (2018) \cite{Sz2018}. 

Note that unimodular random network is closely related to measured equivalence relation: The former originated in group-invariant percolation on graphs and asymptotic analysis of finite networks and so on, and focuses on probabilistic aspects of graphing; while the latter originated in ergodic theory of group actions, and focuses on ergodic aspects of equivalence relations. There should be a similar soficity (finite approximation) for unimodular random networks when there is a soficity for measured equivalence relations (Borel graphs) (\cite{EL2010,DKP2011,Jardon2023,CPTT2025,Sole2025,Ishi2026}). In Lemma~\ref{lem:localmodel}, we show how finite models of a sofic relation recover the joint distribution of vertex and edge labels on rooted balls of a locally finite graphing. See Gaboriau (2010) \cite{Ga2010} and Houdayer (2012) \cite{Hou2012} for measured equivalence relations (orbit equivalences). As said before, in the setting of Schreier coset graphs for free groups, AL conjecture is equivalent to co-soficity (a certain finite approximation) of each invariant random subgroup of the free group. Refer to T. Gelander (2018) \cite{Gel2018} for more information on invariant random subgroups.
 
The finite approximation of mathematical structures is a highly significant topic throughout the mathematics. For example, the finite approximations in triangulated categories are 
the central theme of Neeman (2023) \cite{Nee2022}. Importantly, sofic groups are defined by a kind of finite approximations of groups. Motivated by Gottschalk's conjecture, Gromov (1999) \cite{Gr1999} implicitly introduced sofic groups. The term `sofic' was coined by Weiss (2000) \cite{We2000} from the Hebrew word for finite. Soficity of groups plays an important role in group theory, dynamical system and ergodic theory, and probability theory. For important themes on soficity (finite approximation) of groups, see Thom (2018) \cite{Tho2018}, Bowen (2018) \cite{Bo2018} and Austin (2026) \cite{Aus2026}.

In summary, the following truly foundational mathematical question deserves in-depth consideration: 
\begin{enumerate}
\item[] ``Statistical symmetry in infinite structures'' $+$ ``Appropriate geometric complexity constraints'' $\Longrightarrow$ ``Infinite structures can be approximated by finite structures''?
\end{enumerate}
\vskip 2mm

\noindent{\bf Remarks and further problems.}  Assume $(G,o)$ is an ergodic non-sofic unimodular random graph. For any finite graph $H,$ the event $\{H\preccurlyeq G\}$ is root-shift invariant, thus $\mathbb{P}[H\preccurlyeq G]\in\{0,1\}.$  
By Theorem \ref{thm:main}, $\mathbb{P}[H\preccurlyeq G]=1.$ 
Since the isomorphism types of finite graphs are countable, we have that 
$\mathbb{P}[H\preccurlyeq G,\ \forall\, H\ \text{finite}]=1.$
Particularly, with each $K_n$ being $n$-vertex complete graph, almost surely,
$$K_n\preccurlyeq G,\ n\in\mathbb{N}.$$
This means that $(G,o)$ must contain arbitrarily complex finite graph structures in the sense of minors almost surely. 
In this aspect, an interesting problem is to look for ergodic non-sofic unimodular random graphs with given explicit geometric features.  

Generally, every non-sofic unimodular random rooted graph $(G,o)$ satisfies  
\begin{eqnarray}\label{eq:non-sofic-minor-probability}
\mathbb{P}[K_n\preccurlyeq G,\ n\in\mathbb{N}]>0,
\end{eqnarray}
which implies $(G,o)$ must contain arbitrarily complex finite graph structures in the sense of minors with uniformly positive probability. Indeed, assume \eqref{eq:non-sofic-minor-probability} is wrong, and let 
$$E_n=\{K_n\not\preccurlyeq G\},\ n\in\mathbb{N},$$
we have that 
\begin{eqnarray}\label{eq:minor-excluded-probability}
\mathbb{P}\left[\cup_{n=1}^{\infty}E_n\right]=\lim\limits_{n\rightarrow\infty}\mathbb{P}[E_n]=1\ (\mbox{note}\ E_n\ \mbox{is increasing in}\ n).
\end{eqnarray}
For large enough $n$, let $\mu_n(\cdot)=\mathbb{P}[(G,o)\in\cdot\,\vert\, E_n],$ then $\mu_n$ is the law of a unimodular random graph by the MTP. From Theorem \ref{thm:main}, $\mu_n$ is sofic. By \eqref{eq:minor-excluded-probability}, $(G,o)$ is sofic. A contradiction.

Theorem~\ref{thm:main} imposes no minor exclusion on the finite approximating networks and leaves open the problem of treeability.
The very natural research objective for the next stage is Sol\'e-Pi (2025) \cite[Problem 1.7]{Sole2025}:
\begin{enumerate}
\item[] For any finite graph $H$, must any almost surely $H$-minor-excluded unimodular random rooted graph be treeable?
\end{enumerate}
This problem is not resolved by the increasing-union and planar-soficity arguments used in our paper. Does Theorem \ref{thm:main} hold for any countably infinite graph $H$?

To prove Theorem~\ref{thm:main}, the key is to apply Theorem~\ref{thm:measured} to the rerooting graphing of the given \emph{labelled} network.
The minor condition concerns only the underlying graph, while Lemma~\ref{lem:localmodel} preserves the joint law of the labels in the limit.
The labels may be arbitrarily dependent subject to unimodularity. Is there a minor theory for networks that takes the labels into account?
What substantially weaker geometric conditions on the underlying graph (than the fixed minor free condition) suffice for the AL conjecture?

\section{\bf Notation and preliminaries}\label{sec:prelim}

\subsection{Graphs, minors and grids}\label{subsec:graph-not}
All graphs are undirected and simple. For any graph \(G\), \(V(G)\) and \(E(G)\) are respectively its vertex and edge sets, 
$\deg_G(x)$ is the degree of vertex $x$ in $G$, \(G[A]\) is the induced subgraph on
\(A\subseteq V(G)\), and \(G-A=G[V(G)\setminus A]\). Write \(\Comp(G)\) for its connected components, \(N_G(A)\) for the
neighbors of \(A\) outside \(A\), and \(E_G(A,B)\) for the edges between
disjoint sets \(A,B\). Let \(d_G\) be the shortest-path distance of $G$ (which is $\infty$ between components), and \(N_r^G(A)\)  
the closed radius-\(r\) neighborhood of a set \(A\). A rooted ball \(B_r(G,o)\) is the induced graph on \(N_r^G(\{o\})\) rooted at \(o\).

For any graph \(H\), say $H$ is a minor of $G$, denoted by \(H\preccurlyeq G\), if there are pairwise disjoint, nonempty, connected vertex sets
\((M_v)_{v\in V(H)}\) in \(G\) such that each \(vw\in E(H)\) has an edge
from \(M_v\) to \(M_w\). The sets are called \emph{branch sets}; together
they form a \emph{minor model}. 
When $H$ is finite, all its branch sets may be taken finite. Choose one edge for each required adjacency and join its endpoints within their respective branch sets to a chosen vertex of each set by finite paths. Retain the chosen vertex also for an isolated vertex of $H$. Thus $H$ is a minor of some finite subgraph of $G$, equivalently it can be obtained from such a subgraph by vertex and edge deletions, and edge contractions. 

Write \(K_h\) for the complete graph on \(h\) vertices. The square grid
\(\Grid_m\) has vertex set \([m]^2\), with \([m]=\{1,\ldots,m\}\) for $m\in\mathbb{N}$,
where two vertices are adjacent if and only if they differ by $1$ in one coordinate and
agree in the other. A \emph{grid model} is a minor model of \(\Grid_m\);
the graph need not literally contain a square mesh. The model is
\(U\)-rooted if every branch set meets \(U\). For a finite graph \(F\),
\(\bdim(F,U)\) is the largest order \(m\) of a \(U\)-rooted grid model
(taken as zero if none exists). The Euler genus \(\eg(F)\) is the
minimum Euler genus of a connected closed surface into which \(F\)
embeds. A connected closed surface of Euler characteristic \(\chi\) has
Euler genus \(2-\chi\); in particular the sphere has Euler genus zero.

\subsection{Tree decompositions, separations and tangles}\label{subsec:tree-not}
A \emph{tree decomposition} of \(G\) consists of a tree \(T\) and vertex
sets \(B_t\subseteq V(G)\), called \emph{bags}, indexed by \(t\in V(T)\) such that 
\begin{enumerate}
\item[]$\bigcup\limits_{t\in V(T)}B_t=V(G),$ each edge of \(G\) has both endpoints in a bag,
and $\{t\in V(T):\ x\in B_t\}$ forms a nonempty connected subtree of \(T\) for any \(x\in V(G)\)  
(the running-intersection property).
\end{enumerate}
For a tree edge \(tu\), the overlap \(B_t\cap B_u\) is its \emph{adhesion set}. The adhesion of the decomposition is the supremum
of these sizes, with value zero for any one-bag decomposition.
Its width is $\sup_{t\in V(T)}(|B_t|-1);$ 
and the \emph{treewidth} \(\tw(G)\) is the minimum width over all such decompositions; and set \(\tw(\varnothing)=-1\). Here
$$\mbox{both}\ \vert A\vert\ \mbox{and}\ \#A\ \mbox{denote the cardinality of any set}\ A.$$

The \emph{torso} on \(B_t\) is \(G[B_t]\) with each adhesion set
\(B_t\cap B_u\), \(u\sim_T t\), completed to a clique. A filled edge
need not be an original edge. For example, decompose the cycle
\(1\,2\,3\,4\,1\) into the two bags \(\{1,2,3\}\), \(\{1,3,4\}\).
The common adhesion is \(\{1,3\}\); both torsos are triangles, with
\(13\) representing travel through the other side of the decomposition.
In general, a torso should not be treated as a minor of \(G\) just
because it compresses such travel. The path projection and the
conditions for lifting individual virtual edges are established in
Section~\ref{sec:loc}.

A separation is a pair \((A,B)\) with \(A\cup B=V(G)\) and no edge
between \(A\setminus B\) and \(B\setminus A\). Its order is
\(|A\cap B|\). Read the orientation \(s=(A,B)\) as pointing toward
\(B\), and write \(s^*=(B,A)\) for its reverse. It is proper if both
strict sides are nonempty. The order on oriented separations is
\((A,B)\le (C,D)\) if \(A\subseteq C\) and \(B\supseteq D\); their join
is \((A\cup C,B\cap D)\). Two separations are nested if some orientations
are comparable, and cross otherwise. A proper finite-order separation
is tight if each strict side contains a component of \(G-(A\cap B)\)
whose neighborhood is exactly \(A\cap B\).
Deleting an edge \(tu\) of \(T\) splits the tree into two parts; the
unions of the bags on the two sides form a separation with intersection
exactly \(B_t\cap B_u\).

A (vertex-separation) \emph{tangle} of order \(k\) consistently chooses
one orientation of every separation of order less than \(k\), always
toward a large side, so that the union of any three chosen small sides
does not cover \(V(G)\) (allowing repetitions). In particular, it
describes a direction that cannot be dispersed by small separators;
it is not a distinguished vertex. A \emph{profile} makes consistent
choices subject to the corner condition: if \(s,t\) are chosen and
\(s\vee t\) has order less than \(k\), the reverse \((s\vee t)^*\)
is not chosen. Consistency means that \(s^*,t\) cannot both be chosen
for distinct \(s\le t\) with different underlying separations.
Regularity excludes choices \((V(G),B)\). The robustness condition used
here asks that, for an oriented \(s\) in the profile and a finite-order
\(t\), if both corners \(s\vee t,s\vee t^*\) have order strictly below
\(|s|\), at least one belongs to the profile. These are the conditions
used for the tree-of-profiles result of \cite[Section~2]{EKT2022}.
In Section~\ref{sec:witness}, we construct orientations from finite
terminal sets: the large side retains more than two thirds of the
terminals away from the separator. This gives both the no-three-small-sides
property and the profile and robustness conditions used in the proof.

\subsection{Borel graphs and measured equivalence relations}\label{subsec:borel-not}
A standard Borel space is a measurable space isomorphic to the Borel
space of a Polish space. A Borel graph \(\G\) on \(X\) is a Borel,
symmetric, irreflexive subset of \(X\times X\). It is locally countable
if each vertex has countably many neighbors and locally finite if each
has finitely many. Bounded degree is the stronger condition of one
finite bound for all vertices. The connectedness relation
\(\R_{\G}\) relates vertices joined by a finite path. In the locally
countable case it is a countable Borel equivalence relation: finite
paths can be expressed by compositions of countable Borel relations.
We use the Lusin--Novikov theorem in this form: a Borel relation with
countable vertical sections is a countable union of graphs of Borel
partial functions. In particular the search for a finite path or a
finite subgraph inside an enumerated component is Borel.

For a countable Borel equivalence relation \(\R\) on \(X\), a Borel
measure \(\mu\) is \emph{invariant} if every Borel partial bijection
whose graph lies in \(\R\) preserves \(\mu\). Thus \((X,\mu,\R)\)
is the measured equivalence relation used here; it is
\emph{probability-measure-preserving} (pmp) if \(\mu(X)=1\). For \(A\subseteq X\)
Borel, 
$$\R|_A=\R\cap(A\times A).$$ 
In general \(\R_{\G[A]}\subseteq\R_{\G}|_A\), not equality: on a three-vertex path
with only the two endpoints retained, the restriction relates the
endpoints and the induced graph does not. We keep these two operations
separate in the exhaustion argument. The space \(A\) is a complete
Borel section if it meets each class. A graphing of \(\R\) is a Borel
graph generating \(\R\), and a treeing is a graphing
with acyclic components. Measured treeability only requires a treeing
on a conull invariant Borel set. The graphing originally supplied need
not itself be acyclic.

In the pmp case, the full pseudogroup \([[\R]]\) consists of measurable
partial bijections in \(\R\), modulo null sets. Its trace is
$$\tau(u)=\mu(\{x:u(x)=x\}).$$
We use the partial-permutation formulation of soficity \cite{EL2010,DKP2011}.
For every finite $K\subseteq[[\R]]$ and $\epsilon>0$ there must exist a nonempty finite set $V$ and partial bijections $\widehat u$ of $V$ for $u\in K$ such that
\[
 |\tau_V(\widehat u)-\tau(u)|<\epsilon,\  d_V(\widehat u\widehat v,\widehat{uv})<\epsilon
 \  (u,v,uv\in K).
\]
The trace test is imposed for every $u\in K$. Here $\tau_V$ counts fixed points divided by $|V|$, and $d_V$ is the fraction of inputs at which the outputs differ, treating undefined as a separate value. These finite models are called microstates.
For an invariant $\sigma$-finite measure we require soficity on every Borel set of finite positive measure with normalized restriction, following the normalization convention of \cite[Definition~2.3(ii)--(iii)]{Ishi2026}. Null spaces impose no condition. For instance, the relation of a finite graph with uniform measure has exact finite models. Lemmas~\ref{lem:perm}-\ref{lem:exhaust} prove the permanence
properties in the form needed here, including the passage back from a
complete section.

We use the separation description of a Borel tree decomposition
\cite{Jardon2023,Ishi2026}. In each connected component we use the tree associated with a nested system of distinct proper finite-order separations with finite intervals, taking one node for an empty system. The union of the systems must be Borel. Tree nodes are indexed by their positions in the tree, even when some bags are equal as vertex sets. We do not choose a root per component or require a standard Borel
space of all bags. The standard
Borel object used below is the \emph{incidence space} of vertices
together with bags containing them. Section~\ref{sec:assembly} defines
its counting measure over \(X\) and distinguishes the relation grouping
incidences by original component from the relation grouping them by
bag. In particular, pushing that measure forward to a quotient is
not the same thing as restricting it to a complete section.

\subsection{Useful known results}\label{subsec:inputs}
We list known results used in the sequel. 
\vskip 1mm
{\bf (a)} \textit{Large treewidth forces a grid.}
For each \(m\), a finite graph excluding \(\Grid_m\) as a minor has
treewidth at most \(t(m)\) for some finite \(t(m)\)
\cite{RSgrid1986}. If every finite subgraph of a countable graph has
treewidth at most an integer \(w\), so does the graph
\cite{KT1990}. These apply to unsupported torsos
in Lemma~\ref{lem:unsupported} and to neighborhoods of the
nonplanar witnesses in Lemma~\ref{lem:intrinsic}.

{\bf (b)} \textit{A nested decomposition distinguishes robust profiles.}
For the family of robust regular profiles used here on a connected
locally finite graph, the canonical selection of
\cite[Theorems~1.2 and 6.6]{EKT2022} gives a nested family of
efficient distinguishing separations. In this application their
orders are at most \(a\). The associated tree representation and
tightness are used in Proposition~\ref{prop:decomp}, which separately
checks Borelness of the selection. No measurable choice of the
finite structural decompositions is used.

{\bf (c)} \textit{Finite minor exclusion gives structural torsos.}
We use the rooted-grid formulation of Thilikos and Wiederrecht
\cite[Theorem~1.1]{TW2026}. For each \(h\ge 2\), Theorem~\ref{thm:finiteinput}
of Appendix~\ref{app:structure} gives finite \(b,g\) such that every finite
\(K_h\)-minor-free graph has a tree decomposition whose torsos \(F\) admit
\(U\subseteq V(F)\) with \(\bdim(F,U)\le b\) and \(\eg(F-U)\le g\).
Section~\ref{sec:factors} treats these factor classes without any measurable
choice of \(U\) or of an embedding.

{\bf (d)} \textit{Treeability and planar soficity.}
A locally finite Borel graph with a common finite treewidth bound on its
components generates a treeable relation
\cite[Theorem~1.4]{CPTT2025}; treeable pmp relations are sofic
\cite[Theorem~4]{EL2010}. A pmp relation generated by a locally finite
Borel graph with planar components is sofic
\cite[Theorem~1.2]{Ishi2026}. A proof is given in Appendix~\ref{app:planar}. We also use the compactness
of planarity: a locally finite countable graph is planar if each of its finite subgraphs
is planar, equivalently if neither \(K_5\) nor \(K_{3,3}\) occurs as a
minor. In Section~\ref{sec:factors}, these are applied to different
invariant pieces. Lemma~\ref{lem:exhaust} accounts for the reductions
from locally countable graphs and \(\sigma\)-finite measures.

{\bf (e)} \textit{From graphings back to rooted laws.}
As in the unlabelled case \cite[Section~1]{Ishi2026}, independent continuous auxiliary vertex labels distinguish the vertices of a unimodular random rooted network.
Rerooting along edges then gives a locally finite pmp graphing on which the original vertex and edge labels are Borel.
If its connectedness relation is sofic, Lemma~\ref{lem:localmodel} gives finite approximations to the original labelled law. Section~\ref{sec:main-proofs} applies this observation to each unimodular labelling separately.

\section{\bf Finite terminal sets and measurable decompositions}\label{sec:witness}
Here \(G\) denotes a graph or a connected component under discussion, and \(\G\) the ambient Borel graphing. Throughout Sections~\ref{sec:witness}-\ref{sec:loc} and \ref{sec:assembly}, fix the class $\C$ of Theorem~\ref{thm:transfer} and an \(a\in\mathbb{N}\) bounding its clique number. If $F\in\CS(\C)$, a structural tree decomposition of $F$ can be taken finite: restrict to a finite subtree containing bags for all vertices and edges. Its torsos can only lose edges. In particular,
\begin{equation}\label{eq:adhbound}
 |B_t\cap B_u|\leq a \ (tu\in E(T))
\end{equation}
for such a decomposition, since each adhesion is a clique in a torso in $\C$. We use the separation notation of Section~\ref{subsec:tree-not}.
The two orientations of an unoriented separation are \(s\) and \(s^*\).

A finite pair $(W,Z)$, with $\varnothing\ne Z\subseteq W\subseteq V(G)$ and $G[W]$ connected, is called an \emph{$a$-witness} if
\begin{equation}\label{eq:witness}
 \forall\, S\subseteq W,\ |S|\leq a,\  \exists\, D\in\Comp(G[W]-S):\ |D\cap Z|>\tfrac23|Z|.
\end{equation}
The terminal set $Z$ specifies the orientation
\begin{equation}\label{eq:profile}
 P_Z=\left\{(A,B):\ |A\cap B|\leq a,\ |Z\cap(B\setminus A)|>\tfrac23|Z| \right\}.
\end{equation}
The threshold $2/3$ is chosen so that the small sides of three selected separations cannot cover $Z$. The auxiliary set $W$ makes the witness condition a finite graph test. The profile itself depends only on $Z$.

\begin{lemma}\label{lem:profile}
Every $a$-witness specifies a robust regular $(a+1)$-profile in the sense of Elbracht-Kneip-Teegen \cite[Section~2]{EKT2022}.
\end{lemma}
\begin{proof}
Given $s=(A,B)$ of order at most $a$, apply \eqref{eq:witness} to $S=W\cap A\cap B$. Each component of $G[W]-S$ lies in a strict side of $s$. Thus exactly one orientation of $s$ belongs to $P_Z$. Moreover,
\begin{equation}\label{eq:small}
 (A,B)\in P_Z\ \Longrightarrow\ |A\cap Z|<\tfrac13|Z|.
\end{equation}
In particular, if $A_1,A_2,A_3$ are small sides of selected orientations (with repetitions permitted),
\[
 |Z\cap(A_1\cup A_2\cup A_3)|
 \leq\sum_{i=1}^3|Z\cap A_i|<|Z|.
\]
Consistency follows: if $s\leq t=(C,D)$ and $s^*,t\in P_Z$, then $A\subseteq C$ and $B\supseteq D$, whence $B\cup C=V(G)$. The small sides of $s^*$ and $t$ are $B$ and $C$ respectively, so \eqref{eq:small} gives $|B\cap Z|<\tfrac13|Z|$ and $|C\cap Z|<\tfrac13|Z|$. Therefore $|Z\cap(B\cup C)|\le|B\cap Z|+|C\cap Z|<\tfrac23|Z|$, contradicting $B\cup C=V(G)$. The profile axiom follows from
\[
 s,t,(s\vee t)^*\in P_Z
 \ \Longrightarrow\ A\cup C\cup(B\cap D)=V(G),
\]
again impossible. Regularity holds because $(V(G),B)$ cannot be selected.

For robustness take $s=(A,B)\in P_Z$ and any finite-order separation $t=(C,D)$, with no assumption on $|t|$. Suppose $|s\vee t|,|s\vee t^*|<|s|$. Both joins therefore have order at most $a$. If neither were in $P_Z$, both inverse orientations would be in it. Their small sides, together with that of $s$, satisfy
\[
 A\cup(B\cap D)\cup(B\cap C)=A\cup B=V(G).
\]
This contradicts \eqref{eq:small}. Hence as required, $s\vee t\in P_Z$ or $s\vee t^*\in P_Z$. 
\end{proof}

\begin{proposition}\label{prop:decomp}
A locally finite Borel graph admits a Borel tree decomposition with adhesion at most $a$ whose induced separations are tight and distinguish any two distinct profiles given by $a$-witnesses in the same component.
\end{proposition}
\begin{proof}
In each component the family of witness profiles is countable. Apply Lemma~\ref{lem:profile} and \cite[Theorem~6.6]{EKT2022} to obtain a canonical nested family of efficient distinguishers. Their orders are at most $a$. They are tight by \cite[Lemma~6.1]{EKT2022} and proper since trivial separations distinguish no pair. Bounded order gives finite intervals, so the associated tree realizes precisely this family \cite[Propositions~2.5 and 2.6]{Jardon2023}. This uses the construction from separations to a tree in \cite[Section~3.1]{Ishi2026}. With at most one profile we use the single full bag.

To justify the Borel assertion, we describe the selection, not just its invariance under isomorphisms. In a locally finite Borel graph, Lusin--Novikov uniformization enumerates the vertices of a component from any specified vertex. Finite witnesses can be enumerated and tested by \eqref{eq:witness}. In a connected component a proper finite-order separation has a nonempty separator \(S\).
Code it by the finite triple
\((S,N_G(S)\cap(A\setminus B),N_G(S)\cap(B\setminus A))\).
Every component of \(G-S\) meets \(N_G(S)\), so the triple determines
both strict sides. To code an unoriented separation uniquely, order
the two finite neighbor sets using a fixed Borel order on finite
subsets of \(X\) and place the smaller first. Connectivity in \(G-S\)
is a Borel predicate, witnessed by a finite path. We accept a triple only if the two parts partition $N_G(S)$ into nonempty sets and no component of $G-S$ meets both parts. Thus membership in a side, the partial order and crossing are Borel tests. Equality of witness profiles is a countable test of \eqref{eq:profile} over separations of order at most $a$; the trivial separations never distinguish two witness profiles.

For distinct profiles $P,Q$, let $\mathcal A_{P,Q}$ consist of the unoriented separations of least order distinguishing them, and let $k(P,Q)$ be that order. Put
\[
 \mathcal A_k=\bigcup_{k(P,Q)=k}\mathcal A_{P,Q},\ 
 c_k(s)=\#\left\{u\in\mathcal A_k:\ u\text{ crosses }s\right\}.
\]
The crossing number is finite for $s\in\mathcal A_k$ by \cite[Proposition~6.2]{EKT2022}. With $N_{-1}=\varnothing$, the actual thin-splinter selection of \cite[Theorems~1.2, 6.6]{EKT2022} is
\begin{eqnarray*}
 &&\mathcal B_{P,Q}^{(k)}
   =\{s\in\mathcal A_{P,Q}:\ s\text{ nested with }N_{k-1}\},\\
&& N_k=N_{k-1}\cup
 \bigcup_{k(P,Q)=k}
 \operatorname*{arg\,min}_{s\in\mathcal B_{P,Q}^{(k)}}c_k(s)
 \ \ (0\leq k\leq a).
\end{eqnarray*}
Here $\operatorname{arg\,min}$ includes all minimizers; the theorem ensures nonemptiness of the candidate sets and nestedness of the resulting union. Every operation is Borel: the profile and separation tests are countable within a component, counting uses distinct separation codes, and the minimum is over natural numbers. In testing the recursion we enumerate pairs of witnesses, so no choice of a representative for a profile is needed. Thus $\N=N_a$ is a Borel subset of the separation space. This is the criterion for a Borel tree decomposition in \cite[Definition~3.5]{Ishi2026}.
\end{proof}

\section{\bf Geometry of a bag and localization of a profile}\label{sec:loc}
This section shows two complementary uses of adhesion cliques. For a tree decomposition with bags $B_t$, fix $B=B_t$, let $S_u=B_t\cap B_u$ for $u\sim t$, and put
\[
 O_u=\Big(\bigcup_{v\in T_u}B_v\Big)\setminus B, \ L_B=G[B]\cup\bigcup_{u\sim t}K_{S_u},
\]
where $T_u$ is the component of $T-t$ containing $u$. The running-intersection property gives a disjoint partition of $V(G)\setminus B$ by the $O_u$, with
\begin{equation}\label{eq:outside}
 N_G(O_u)\cap B\subseteq S_u,\
 E_G(O_u,O_v)=\varnothing\ (u\ne v).
\end{equation}
Consequently any path whose endpoints lie in $B$ projects to a walk in $L_B$ by replacing each excursion through $O_u$ by a clique edge of $S_u$. The projected walk uses only the original path's vertices in $B$. In particular the torso of a nonempty bag in a connected graph is connected. If the induced separation at $tu$ is tight, then there is also a component in $O_u$ adjacent to every vertex of $S_u$. In this case each virtual edge of $K_{S_u}$ lifts to a finite path with interior in $O_u$. No simultaneous disjointness of these lifts is asserted.

Call a bag \emph{supported} if it contains the terminal set of an $a$-witness in $G$, and \emph{unsupported} otherwise. The witness graph $G[W]$ need not lie in the bag. By Proposition~\ref{prop:decomp}, all witnesses supported by one bag specify the same profile: each bag lies in one closed side of each selected separation and therefore its terminals can orient that separation only toward that side. Two distinct profiles would differ on a selected separation.

\begin{lemma}[Unsupported bags]\label{lem:unsupported}
In the decomposition of Proposition~\ref{prop:decomp}, the torso of every unsupported bag has treewidth at most $t(3a^2+1)$, where $t(m)$ is a treewidth bound for finite graphs excluding the $m\times m$ grid minor.
\end{lemma}
\begin{proof}
The obstruction to lifting a torso path avoiding a small set $S\subseteq V(G)$ is that its virtual edges may pass through $S$ outside the bag. By \eqref{eq:outside}, it suffices to block adhesions of the outside regions hit by $S$. Put
\begin{equation}\label{eq:enlarged}
 S_B=(S\cap B)\cup\bigcup_{u:\,S\cap O_u\ne\varnothing}S_u.
\end{equation}
For $|S|\leq a$, the regions $O_u$ are disjoint and $|S_u|\leq a$, so
\begin{eqnarray*}
 |S_B|\leq |S\cap B|+a\,|S\setminus B|\leq a|S|\leq a^2=:q.
\end{eqnarray*}
Choose once a lift for each virtual edge used in a finite torso model, specifying a corresponding adhesion if there is more than one. A path in this model avoiding $S_B$ lifts to a walk avoiding $S$: for each virtual edge used, the associated outside region is disjoint from $S$, and the endpoints avoid $S\cap B$.

Suppose $L_B$ contains a model of $\Grid_m$, where $m=3q+1$. Write $M_{ij}$ for its disjoint connected finite branch sets, $1\leq i,j\leq m$, and select a terminal $z_{ij}\in M_{ij}$. Let $Z=\{z_{ij}\}$, so $|Z|=m^2$. Choose a finite connected subgraph spanning each branch set and one model edge for every grid adjacency. Lift the virtual edges in this finite graph, and let $W$ be the union of the vertices of the model and of all the lifted paths. Thus $G[W]$ is finite and connected and $Z\subseteq W\cap B$.

For $S\subseteq W$ of size at most $a$, at most $q$ branch sets meet $S_B$. At least $m-q$ grid rows and at least $m-q$ columns contain none of these branch sets. The union of all such rows with any one such column is connected in the finite model and avoids $S_B$. Its lift is contained in $G[W]-S$ and contains at least $(m-q)m$ terminals. Hence one component $D$ of $G[W]-S$ satisfies
\[
 \frac{|D\cap Z|}{|Z|}\geq\frac{(m-q)m}{m^2}
 =1-\frac q{3q+1}>\frac23.
\]
Thus $(W,Z)$ is an $a$-witness supported by $B$, a contradiction. The grid is excluded. The finite excluded-grid theorem \cite{RSgrid1986} and treewidth compactness \cite{KT1990} give $\tw(L_B)\leq t(m)$.
\end{proof}

\begin{lemma}[Common-profile localization]\label{lem:localization}
Let $G$ be connected and locally finite, with $G\in\CS(\C)^\omega$. For $n\ge1$, let $M_1,\ldots,M_n$ be disjoint finite connected vertex sets, each containing an $a$-witness $(W_i,Z_i)$ with $Z_i\subseteq W_i\subseteq M_i$, and suppose
\begin{equation}\label{eq:common}
 P_{Z_1}=\cdots=P_{Z_n}.
\end{equation}
Then every graph $J$ modeled by the branch sets $M_1,\ldots,M_n$ is in $\C$.
\end{lemma}
\begin{proof}
We first transfer the common orientation to a finite graph, then use it to locate all branch sets in one structural torso.

For any $S\subseteq V(G)$, $|S|\leq a$, set $S'=S\cap W_i$. The witness condition \eqref{eq:witness} supplies a component $D'_i$ of $G[W_i]-S'$ with $|D'_i\cap Z_i|>2|Z_i|/3$. Since $G[W_i]-S'$ is an induced subgraph of $G-S$, the set $D'_i$ lies in a unique component $D_i$ of $G-S$, and therefore $|D_i\cap Z_i|>2|Z_i|/3$. If $D_i\ne D_j$, then the separation
\[
 s=\left(V(G)\setminus D_i,D_i\cup S\right)
\]
has $|s|=|S|\leq a$ and satisfies $s\in P_{Z_i}$ and $s^*\in P_{Z_j}$, contrary to \eqref{eq:common}. Consequently all the $D_i$ coincide. Select a finite connected subgraph $P_S$ of that common component containing more than $2|Z_i|/3$ terminals of every $Z_i$; this requires only finitely many connecting paths.

The space $\mathcal K_a=\{S\subseteq V(G):\ |S|\leq a\}$ is closed in $\{0,1\}^{V(G)}$, since possessing at least $a+1$ distinct elements is an open condition. It is therefore compact. The sets
\[
 U_P=\{S\in\mathcal K_a:\ S\cap V(P)=\varnothing\}
\]
are open for finite $P$, and the sets $U_{P_S}$ cover $\mathcal K_a$. Choose a finite subcover $U_{P_1},\ldots,U_{P_\ell}$. Take a finite connected subgraph $F\subseteq G$ containing all $M_i$ with their induced edges, the edges modeling $J$, and the subgraphs $P_1,\ldots,P_\ell$ (adding finite connecting paths if necessary). For every $S\subseteq V(F)$, $|S|\leq a$, some $P_j$ avoids $S$. Since $F$ contains the edges of each $P_j$, any such $P_j$ remains connected in $F-S$ and therefore lies in a single component of $F-S$; that component meets every $Z_i$ in more than two thirds of its terminals. We have thus obtained the simultaneous majority property
\begin{equation}\label{eq:simultaneous}
 \forall\, S\subseteq V(F),\ |S|\leq a,\  \exists\, D\in\Comp(F-S):\
 |D\cap Z_i|>\tfrac23|Z_i|\ (1\leq i\leq n).
\end{equation}
The quantifiers in \eqref{eq:simultaneous} are essential: one common component works for all terminal sets after every permitted deletion.

Since $F\in\CS(\C)$, choose a finite tree decomposition with torsos in $\C$; \eqref{eq:adhbound} bounds its adhesion by $a$. Each tree edge defines a separation of order at most $a$. By \eqref{eq:simultaneous}, orient this edge toward the strict side containing the common majority. Let $B$ be the bag at a sink of the finite oriented tree. Each $M_i$ meets $B$: otherwise its connectedness and \eqref{eq:outside} put $M_i$, and hence $Z_i$, entirely in one outside region, forcing an edge directed away from the sink.

Set $M'_i=M_i\cap B$. These sets are nonempty and disjoint. The path projection preceding Lemma~\ref{lem:unsupported} shows $L_B[M'_i]$ is connected. For any edge $ij\in E(J)$, a modeling edge joins $M_i$ to $M_j$. If its endpoints both lie in $B$ it joins $M'_i$ to $M'_j$. Otherwise the endpoints outside $B$ lie in one region $O_u$ by \eqref{eq:outside}. Both $M_i$ and $M_j$ meet $S_u$: a connected set extending into $O_u$ from $B$ must meet it, and an endpoint in $B$ adjacent to $O_u$ lies in $S_u$. Since $S_u$ is a clique of $L_B$, there is again an edge joining the two intersections. Thus
\[
 J\preccurlyeq L_B,\ L_B\in\C\ \Longrightarrow\ J\in\C,
\]
by minor closure. This argument projects models into a finite torso; it does not require the torso to be a minor of $G$.
\end{proof}

We will use the following direct consequence. Partition $G$ into connected cells $C_i$, each containing a finite witness whose terminal set lies in the same supported bag $B$ of Proposition~\ref{prop:decomp}. Let $J$ be their simple quotient, with two cells adjacent if an original edge joins them. The empty subgraph belongs to $\C$ by minor closure whenever such a component exists. Given a nonempty finite subgraph $J_0\subseteq J$, take within each of its cells a finite connected $M_i$ containing the witness and the endpoints of the finitely many edges modeling $J_0$. The witnesses have the same profile. Hence
\begin{equation}\label{eq:quotientclass}
 J_0\in\C\ \text{for every finite}\ J_0\subseteq J,
 \ \text{that is,}\ J\in\C^\omega.
\end{equation}
This statement allows infinite cells and a locally countable quotient: only finite branch sets enter the minor argument.

\section{\bf Permanence properties of measured soficity}\label{app:measured}
This section gives the measure-theoretic arguments used in Sections~\ref{sec:assembly}--\ref{sec:factors}. They explain why no finite measure on the entire space of bag incidences or on the whole quotient needs to be constructed.

We also use treeability under restriction. Given a Borel treeing and
a Borel set \(A\), work in the saturation of \(A\). From each vertex
outside \(A\), choose Borelly a neighbor whose distance to \(A\) is one
less, and iterate to a representative in \(A\). The resulting cells
are connected. The quotient forest on \(A\) is Borel by countable
uniformization and generates the restricted relation. Thus a treeable
relation with an invariant \(\sigma\)-finite measure is sofic: apply
Elek--Lippner \cite{EL2010} on each normalized finite positive-measure restriction.
Indeed, a locally countable treeing splits into countably many Borel matchings by decomposing its oriented edges into partial injections and splitting these further into pieces with disjoint domain and range using a countable separating family. Each matching acts by an involution fixing the remaining points.
\begin{lemma}\label{lem:perm}
For countable Borel equivalence relations with invariant $\sigma$-finite measures, soficity is preserved by Borel restriction, passage to subrelations, increasing unions of subrelations and countable disjoint unions on invariant Borel sets. If $A$ is a complete Borel section for $\R$ and $(A,\mu|_A,\R|_A)$ is sofic, then $(X,\mu,\R)$ is sofic.
\end{lemma}
\begin{proof}
For a probability measure $\mu$, write $[[\R]]$ for the inverse semigroup of measurable partial bijections modulo null sets, with trace $\tau(u)=\mu(\{x:\ u(x)=x\})$. A convenient metric is the measure of the symmetric difference of the graphs of the maps, counted at source vertices:
\[
 d_1(u,v)=\mu(\dom u)+\mu(\dom v)-2\tau\left(v^{-1}u\right).
\]
Thus $d_1$ lies between the partial-map Hamming distance and twice that distance. We recall some details of the finite tests. An approximate idempotent $p$ can be replaced by the identity on its fixed points at cost at most $d_1(p^2,p)$, since $p^2x=px$ on the domain forces $px=x$ by injectivity. The trace tests therefore model the zero and unit by the empty and full identities up to vanishing error. For $v=u^{-1}$ test $uvu=u$ and $vuv=v$, including intermediate products. The first identity forces the model of $v$ to reverse all but a vanishing fraction of the arrows of the model of $u$, and the second controls the remaining arrows of $v$. Thus domain and range projections, and hence $d_1$ by the displayed formula, are approximated on any prescribed finite list. Products of projections give intersections. Complements and finite disjoint unions of projections follow from disjointness and the trace totals. In particular any fixed finite partition can be modeled by an exact partition after changing a vanishing proportion of points. Invariance gives
\begin{align*}
& |\tau(u)-\tau(v)|\leq d_1(u,v),\\
& d_1\left(uv,u'v'\right)\leq d_1\left(u,u'\right)+d_1\left(v,v'\right).
\end{align*}
Subrelations restrict the family of tests. For restriction to a positive-measure Borel set $B$, add $\id_B$ to the finite tests, replace its approximate idempotent by the identity on its approximate support, and restrict the finite model to that support; the support has asymptotic relative size $\mu(B)>0$. The equations $u=\id_Bu\id_B$ for the restricted tests give vanishing error when they are restricted to this support, so the normalized traces and multiplication estimates converge. This gives the restriction case of \cite[Lemma~2.6(ii)]{Ishi2026}.

For $\R_n\uparrow\R$, in probability measure define
\[
 D_n(u)=\{x\in\dom u:\ (x,u(x))\in\R_n\},\ u_n=u|_{D_n(u)}.
\]
Then $u_n\in[[\R_n]]$ and
\begin{align*}
 d_1(u_n,u)&=\mu(\dom u\setminus D_n(u))\longrightarrow0,\\
 d_1(u_nv_n,(uv)_n)&\leq d_1(u_n,u)+d_1(v_n,v)+d_1((uv)_n,uv)\longrightarrow0.
\end{align*}
For a fixed finite family of tests choose $n$ making all these errors and trace differences small. A microstate for $\R_n$ on the restricted tests and their products approximates the original tests with arbitrarily small additional error. This proves the union property. For disjoint unions, use disjoint finite models in the prescribed component proportions, approximated by rational weights. For countably many summands discard a tail of arbitrarily small total probability. The $\sigma$-finite versions follow by restriction to each finite positive-measure set (restriction commutes with increasing unions).

We detail the complete-section assertion. First, finite amplification of a probability relation by a full finite equivalence relation on $[m]$ preserves soficity with the normalized product measure. Indeed, a partial bijection of $A\times[m]$ is a matrix of partial bijections $(u_{ij})$ on $A$, from copy $j$ to copy $i$. Its normalized trace and products are described by
\[
 \tau_m(u)=\frac1m\sum_i\tau(u_{ii}),\ (uv)_{ij}=\bigsqcup_k u_{ik}v_{kj}.
\]
Domains within each column and ranges within each row are disjoint. To model a finite family of matrices, take microstates for all their entries, the relevant projections, products and disjoint unions. Fix that finite family of tests once and for all. Orthogonality of domain and range projections gives overlaps of vanishing relative size in the models: for each tested domain or range projection $p$, the model defect $d_1(\widehat p,\widehat p^2)$ and the pairwise overlaps $d_1(\widehat p\widehat q,0)$ for distinct orthogonal projections tend to $0$ along the microstate sequence. Remove all overlaps to obtain genuine partial bijection matrices; each entry changes by an amount controlled by the sum of these vanishing defects, hence the $d_1$-error of every entry tends to $0$. A disjoint union of finitely many entries is modeled by their union after this correction: the summands are restrictions of the union (tested through products with domain projections), and equality of the total domain sizes rules out any residual part of positive limiting size. Trace and product estimates then pass to the limit because 
both trace and multiplication satisfy the preceding estimates. This proves finite amplification. For a $\sigma$-finite base exhaust $A\times\mathbb N$ by $A_n\times[n]$, with $A_n\uparrow A$ of finite measure. On each finite-measure test set extend the exhausting restricted relations by the identity on the remainder. The increasing-union assertion gives countable amplification.

Now choose a Borel map $p:\,X\to A$ with $x\mathrel{\R}p(x)$ by countable uniformization. Number the fibers of $p$ Borelly by distinct $j(x)\in\mathbb N$. Then
\[
 \phi(x)=(p(x),j(x))
\]
is a Borel embedding of $\R$ into the amplification of $\R|_A$; its image is Borel by injectivity. On the piece $j(x)=k$, the map $p$ is an injective partial map in $\R$, and therefore measure preserving. Consequently
\[
 \phi_*\mu=(\mu|_A\otimes\#)|_{\phi(X)}.
\]
Restriction of the sofic amplification proves the complete-section assertion. If $A$ is null, its saturation is null by countable invariance, and the assertion is vacuous.
\end{proof}

\begin{lemma}[Exhaustion]\label{lem:exhaust}
Let $\mathcal D$ be a subgraph-closed class of countable graphs. If locally finite Borel graphs with components in $\mathcal D$ generate sofic relations for every invariant probability measure, then the same holds for locally countable Borel graphs with invariant $\sigma$-finite measures. The hypothesis may equivalently be imposed only for bounded-degree graphs.
\end{lemma}
\begin{proof}
Enumerate neighbors of each vertex by distinct positive integers using Lusin--Novikov uniformization. Keep in $\G_n$ only those edges whose two endpoint indices are at most $n$. Then $\Delta(\G_n)\leq n$ and $\G_n\uparrow\G$. Choose Borel sets $X_n\uparrow X$ of finite measure, and let $\R_n$ be the connectedness relation of $\G_n[X_n]$ extended by the identity outside $X_n$. All its nontrivial components lie in $\mathcal D$, and each connecting path in $\G$ eventually lies in $\G_n[X_n]$. Thus
\[
 \R_n\uparrow\R_{\G}.
\]
For $\mu(X_n)>0$, the hypothesis applies on $X_n$ with the normalized restriction measure. For any fixed Borel $B$ of finite positive measure, $\R_n|_B$ is the disjoint union of its restriction to $B\cap X_n$ and an identity relation, hence sofic by Lemma~\ref{lem:perm}; zero-measure pieces are ignored. The same lemma gives soficity of $\R_{\G}|_B$. As $B$ was arbitrary, the conclusion follows.
\end{proof}

\section{\bf Proof of Theorem~\ref{thm:transfer} via a measured assembly}\label{sec:assembly}
We use measured conventions of Section~\ref{subsec:borel-not} and permanence results of Lemmas~\ref{lem:perm}-\ref{lem:exhaust}.

Assume first that $\G$ is locally finite, $\mu(X)=1$, and each component belongs to $\CS(\C)^\omega$. The assembly proceeds in three steps. Unsupported bags have torsos of bounded treewidth by Lemma~\ref{lem:unsupported}, so their incidence relation is treeable and hence sofic. Supported bags are reduced, via a Borel cell partition and quotient, to a graphing whose components lie in $\C^\omega$, to which the hypothesis of Theorem~\ref{thm:transfer} applies; we work throughout with restriction measures on complete sections, because the push-forward of the incidence measure need not be invariant. Soficity on the two invariant pieces of the incidence space, together with Ishikura's gluing along the decomposition tree, returns soficity of $(X,\mu,\R_{\G})$. Apply Proposition~\ref{prop:decomp}. The incidence space and its two relations are
\begin{align*}
& Y=\{(x,t):\ x\in B_t\},\ p(x,t)=x,\\
& (x,t)\mathrel{\Pp}(y,u)\iff x\mathrel{\R_{\G}}y,\\
& (x,t)\mathrel{\Q}(y,u)\iff t=u.
\end{align*}
Here the bag labels are understood within the forest of decompositions, so distinct components have distinct labels. The bag-index space need not be standard Borel; nevertheless $Y$ is standard Borel, $p$ is Borel, and $\Pp,\Q$ are countable Borel relations by \cite[Proposition~3.1]{Jardon2023} together with the definitions of the two relations immediately thereafter, and by \cite[Section~3.1]{Ishi2026}. In detail, a non-isolated tree node is coded by any oriented tree edge ending there. Two distinct oriented edges end at the same node exactly when the first immediately precedes the reverse of the second in the separation order \cite[Section~2]{Jardon2023}. Bag membership is membership in all sides pointing into that node along incident edges. These are countable Borel tests in a component. At each $x$ retain the first code for each incident bag in an enumeration based at $x$, using a separate symbol for a one-node tree. This also makes the two end incidences of each adhesion vertex Borel. Equip $Y$ with the counting measure over $X$,
\begin{equation}\label{eq:incmeasure}
 \nu(E)=\int_X\#\left(E\cap p^{-1}(x)\right)\,{\rm d}\mu(x).
\end{equation}
Since the fibers are countable, Borel numbering embeds $Y$ into $X\times\mathbb N$ and identifies \eqref{eq:incmeasure} with the restriction of $\mu$ times counting measure. It is $\sigma$-finite and $\Pp$-invariant, hence $\Q$-invariant.

The following implication is due to Ishikura \cite[Lemmas~3.6 and 3.8]{Ishi2026}. We prove it for our setting in Lemma~\ref{lem:bridge} of Appendix~\ref{app:models}.
\begin{equation}\label{eq:glue}
 (Y,\nu,\Q)\text{ sofic}\ \Longrightarrow\  (X,\mu,\R_{\G})\text{ sofic}.
\end{equation}
The point of this lemma is that the decomposition is a genuine tree. Choosing one vertex in each nonempty adhesion gives a treeable relation $\mathcal T$ on $Y$ and the free product $\Pp=\Q*\mathcal T$. It is this free product, not an arbitrary join of sofic relations, that preserves soficity. Every adhesion used here is nonempty because the original component is connected and the selected separations are proper.

Let $Y_{\rm s}$ and $Y_{\rm u}$ denote the supported and unsupported bag incidences. They are $\Q$-invariant Borel sets: from an incidence $(x,t)$ enumerate the finite witnesses in the original component and test whether every terminal has an incidence in its $\Q$-class. The torso graph on $Y_{\rm u}$ is Borel (for a virtual edge test the countably many incident tree edges for an adhesion containing both vertices), with connectedness relation $\Q|_{Y_{\rm u}}$. It is also locally finite. Indeed, for \(x\in B\), every adhesion
\(S_u\) containing \(x\) is tight on the outside: \(x\) has an
original neighbor in \(O_u\). The outside regions \(O_u\) are disjoint,
so at most \(\deg_G(x)\) of these adhesions contain \(x\); each
contributes at most \(a-1\) virtual neighbors. Thus
\(\deg_{L_B}(x)\le a\deg_G(x)\). Borelness of the torso graph and connectedness of each individual torso are also recorded in \cite[Section~3.2 and Lemma~3.10]{Ishi2026}.
Its components have bounded treewidth by Lemma~\ref{lem:unsupported}. By the treeability theorem, soficity of treeable relations and Lemmas~\ref{lem:perm} and~\ref{lem:exhaust},
\begin{equation}\label{eq:unsupportedsofic}
 (Y_{\rm u},\nu|_{Y_{\rm u}},\Q|_{Y_{\rm u}})\text{ is sofic}.
\end{equation}

For a supported bag, our strategy is to construct a quotient of the \emph{whole original component} by connected cells containing witnesses for the bag. Equation~\eqref{eq:quotientclass} controls this quotient. Working with the whole component is necessary because a finite witness may extend outside the bag. The copies and the quotient must be constructed on standard Borel spaces, without assuming a Borel space of bag labels.
\vskip 1.5mm

\paragraph{\bf Copies of supported components.}
Consider the Borel set
\[
 Z_0=\left\{(x,y)\in X\times Y_{\rm s}:x\mathrel{\R_{\G}}p(y)\right\}.
\]
For each $x$, its section is countable. Enumerate it Borelly, identifying two indices precisely when the corresponding $y$'s are $\Q$-equivalent, and keep the least index in each class. The resulting Borel subset $\widehat Y\subseteq Z_0$ consists of one copy of every vertex $x$ for every supported bag in its component. In the notation $(x,t)$ for these copies, define $\widehat p(x,t)=x$ and $\widehat\Q$ by equality of the bag labels. Formally this is the Borel test of $\Q$-equivalence of the second coordinates in $Z_0$. Every fiber of $\widehat p$ and every $\widehat\Q$-class is countable. Membership of a vertex $z$ in the distinguished bag is tested by searching the $\Q$-class of the retained second coordinate for an incidence projecting to $z$. The natural injection $Y_{\rm s}\hookrightarrow\widehat Y$ is Borel by the enumeration construction, and identifies $\Q|_{Y_{\rm s}}$ with the restriction of $\widehat\Q$.

As in \eqref{eq:incmeasure}, define
\[
 \widehat\nu(E)=\int_X\#\left(E\cap\widehat p^{-1}(x)\right)\,{\rm d}\mu(x).
\]
Numbering the fibers embeds this space into the countable amplification of $(X,\mu,\R_{\G})$. Thus $\widehat\nu$ is invariant for $\widehat\Q$ and $\sigma$-finite, and its restriction to the embedded $Y_{\rm s}$ equals $\nu|_{Y_{\rm s}}$. Give $\widehat Y$ the graph $\widehat\G$ with edges between copies of adjacent original vertices having equal bag label. Each component is the original graph equipped with a distinguished supported bag. Its connectedness relation is $\widehat\Q$.
\vskip 1.5mm

\paragraph{\bf Connected cells.}
In a copy with distinguished bag $B$, let $m_B$ be the least size of a witness set $W$ whose terminal set lies in $B$. It is finite and is a Borel, componentwise constant integer (for each size test existence in the countable enumeration, then minimize over sizes). Consider only such witness sets of size $m_B$, taking each set once. Join two distinct sets if they intersect. This is a locally finite Borel conflict graph on the space of finite sets in $\widehat Y$: all connected sets of size $m_B$ meeting any fixed vertex lie in a finite ball of radius $m_B-1$. A Borel maximal independent set exists by the following elementary construction. Countably color the conflict graph properly using a countable Borel separating family (each vertex needs only a finite prefix separating it from its finitely many neighbors), then process colors in order and retain vertices having no previously retained neighbor. This gives disjoint witness sets, called seeds, with at least one seed in every copy. For each seed select one eligible terminal set from its finite family of subsets, using a fixed Borel order.

Assign each vertex to a seed at minimum graph distance, breaking ties by a fixed Borel linear order on the space of seeds. Only finitely many seeds tie at that distance because they are disjoint and meet a finite ball. Thus the assignment is Borel. For a vertex $x$ assigned to $W$ with $d(x,W)>0$, choose a neighbor $x'$ on a shortest path to $W$. For every other seed $W'$,
\[
 d(x',W')\geq d(x,W')-1\geq d(x,W)-1=d(x',W).
\]
If equality gives a tie at $x'$, then a tie held at $x$, so $W$ still has priority. Iterating shows that every vertex reaches its seed within its assigned cell. Each seed is connected and is contained in its own cell. This proves that the cells are connected and partition each copy.
\vskip 1.5mm

\paragraph{\bf Soficity of the quotient and return to the incidence space.}
Select the least vertex in each finite seed and let $A\subseteq\widehat Y$ be the set of selected representatives. This is Borel (the seed-to-representative map is injective). The cell assignment defines a Borel map $f:\widehat Y\to A$. On $A$, define the simple graph $\mathcal J$ by
\[
 r\sim_{\mathcal J}s\iff r\ne s\text{ and }\exists xy\in E(\widehat\G):\ f(x)=r,\ f(y)=s.
\]
This is a locally countable Borel graph: in a common $\widehat\Q$-class the edge test is a countable search. Its components are the quotients of the copies. Every copy is connected, so its quotient is connected, and
\begin{equation}\label{eq:quotientrelation}
 \R_{\mathcal J}=\widehat\Q|_A,
 \ J\in\C^\omega\ \text{for each component }J\text{ of }\mathcal J.
\end{equation}
The class assertion follows from \eqref{eq:quotientclass}. The hypothesis of Theorem~\ref{thm:transfer}, extended by exhaustion, proves soficity of $(A,\widehat\nu|_A,\widehat\Q|_A)$. The use of the restriction measure is essential: 
We use the restriction measure because the push-forward $f_*\widehat\nu$ need not be invariant.

Since $A$ is a complete Borel section (it meets every $\widehat\Q$-class), the complete-section property in Lemma~\ref{lem:perm} and restriction give
\begin{align*}
 (A,\widehat\nu|_A,\widehat\Q|_A)\text{ sofic}
 &\ \Longrightarrow\ (\widehat Y,\widehat\nu,\widehat\Q)\text{ sofic}\\
 &\ \Longrightarrow\ (Y_{\rm s},\nu|_{Y_{\rm s}},\Q|_{Y_{\rm s}})\text{ sofic}.
\end{align*}
Together with \eqref{eq:unsupportedsofic} this proves soficity of $(Y,\nu,\Q)$ by disjoint union. Use \eqref{eq:glue} to get soficity of $(X,\mu,\R_{\G})$. Finally $\CS(\C)$ is subgraph-closed: restricting a decomposition to a subgraph only removes vertices and edges from the original torsos. Lemmas~\ref{lem:perm} and~\ref{lem:exhaust} thus give the locally countable and $\sigma$-finite version. This proves Theorem~\ref{thm:transfer}.$\hfill \Box$

\section{\bf Soficity of the structural factors}\label{sec:factors}
Recall \(\bdim(F,U)\) and \(\eg(F)\) from Section~\ref{subsec:graph-not}. For integers $b,g\geq 0$, define
\begin{equation}\label{eq:class}
 \C_{b,g}=\left\{F\text{ finite}:\ \exists\, U\subseteq V(F),\ \bdim(F,U)\leq b,\ \eg(F-U)\leq g\right\}.
\end{equation}
In this notation, Theorem~\ref{thm:finiteinput} of Appendix~\ref{app:structure} gives, for each $h\ge2$, finite $b,g$ such that every finite $K_h$-minor-free graph belongs to $\CS(\C_{b,g})$. This is the qualitative part of the structure theorem of Thilikos and Wiederrecht \cite[Theorem~1.1]{TW2026}.

We prove the soficity property of the factors without making any measurable selection of $U$. The idea is that every small nonplanar subgraph must either meet $U$ or use one of the finitely many topological defects of $F-U$. Bounded rooted-grid bidimensionality controls the treewidth near $U$; bounded genus controls the number of disjoint defects. Together they give a Borel exhaustion determined entirely by the graph.

\begin{lemma}\label{lem:class}
The class $\C_{b,g}$ is minor-closed and its clique number is bounded in terms of $b,g$.
\end{lemma}
\begin{proof}
Suppose $F\in\C_{b,g}$ with modulator $U$, and $J\preccurlyeq F$ is given by branch sets $M_v$, $v\in V(J)$. Set $U'=\{v:\ M_v\cap U\ne\varnothing\}$. A $U'$-rooted grid model in $J$ lifts, by taking unions of branch sets, to a $U$-rooted grid model in $F$. Hence
\[
 \bdim(J,U')\leq\bdim(F,U)\leq b;
 \ J-U'\preccurlyeq F-U
 \ \Longrightarrow\ \eg(J-U')\leq g.
\]
Thus $J\in\C_{b,g}$. If $K$ is a clique of $F$, then
\[
 |K\cap U|\leq(b+1)^2-1,
 \ |K\setminus U|\leq c_g,
\]
where $c_g$ bounds the size of a complete graph embeddable in Euler genus $g$, by Euler's edge inequality. The first bound follows by taking singleton branch sets for the vertices of a $(b+1)\times(b+1)$ grid inside the clique. Therefore $|K|\leq (b+1)^2-1+c_g$.
\end{proof}

For any finite or countably infinite graph $F$ with maximum degree at most $D$, set 
$$B_D(r)=\sum_{j=0}^r D^j,\  \mbox{using}\ D^0=1.$$ 
This bounds every radius-$r$ ball. Define the intrinsic region
\[
 W_r(F)=\bigcup\left\{V(P):\ P\subseteq F\text{ connected and nonplanar},\ |V(P)|\leq r\right\}.
\]
We allow finite subgraphs, not necessarily induced; enlarging the edge set on a witness's vertices preserves its two defining properties.

\begin{lemma}[Intrinsic exhaustion]\label{lem:intrinsic}
The exhaustion below is defined intrinsically from the graph, so as to avoid any measurable selection of a modulator $U$ or of a surface embedding.
For $G\in\C_{b,g}^{\omega}$ of maximum degree at most $D$ and $r\geq1$,
\begin{equation}\label{eq:intrinsic}
 \tw\left(G[W_r(G)]\right)+1\leq \Bigl(t(b+1)+1+gr\Bigr) B_D(r).
\end{equation}
Here \(t(m)\) is the excluded-grid bound of Section~\ref{subsec:inputs}.
\end{lemma}
\begin{proof}
First let $F\in\C_{b,g}$ be finite with maximum degree at most $D$ and take $U$ as in \eqref{eq:class}. Partition $N_r^F(U)$ into cells $C_u$ indexed by $u\in U$, assigning each vertex to a nearest $u$ with ties resolved by a fixed ordering of $U$. A shortest path toward the chosen center preserves the assignment, so the cells are connected, and
\[
 u\in C_u\subseteq N_r^F(\{u\}),\ |C_u|\leq B_D(r).
\]
Contract the cells in $F\left[N_r^F(U)\right]$ to obtain $J$. Every branch set of a minor in $J$ lifts to a connected set meeting $U$. Consequently
\[
 \bdim(F,U)\leq b\ \Longrightarrow\
 \Grid_{b+1}\not\preccurlyeq J\ \Longrightarrow\
 \tw(J)\leq t(b+1).
\]
Expand each quotient vertex in every bag of a tree decomposition of $J$ to its cell. The running-intersection property is preserved because a vertex in a cell appears exactly in the bags containing its center. Edges within and between cells are covered. Thus
\begin{equation}\label{eq:neigh}
 \tw\left(F\left[N_r^F(U)\right]\right)+1\leq \Bigl(t(b+1)+1\Bigr)B_D(r).
\end{equation}
This also holds when $U$ is empty.

In $F-U$ take a maximal vertex-disjoint family $P_1,\ldots,P_m$ of connected nonplanar graphs of size at most $r$. Then $m\leq g$. To see this for either orientable or nonorientable genus, embed $F-U$ in a closed connected surface $\Sigma$ with $\eg(\Sigma)\leq g$, take disjoint connected regular neighborhoods of the $P_i$, and cut along their boundary circles. Capping the boundaries of all resulting components gives closed surfaces of Euler genera $e_1,\ldots,e_k$. (Each capped neighborhood of a nonplanar finite graph has Euler genus at least $1$, since a nonplanar graph does not embed on the sphere.) If there are $c$ cutting circles, the incidence graph of the components is connected, so $c\geq k-1$. Cutting along these two-sided circles preserves total Euler characteristic. Capping adds $2c$ in either orientability type. Hence 
\begin{align*}
& 2-\eg(\Sigma)=\sum_{j=1}^k(2-e_j)-2c,\\
& \eg(\Sigma)=\sum_{j=1}^k e_j+2(c-k+1)\geq \sum_{j=1}^k e_j\geq m.
\end{align*}
The last inequality uses the $m$ capped neighborhoods, each containing a nonplanar graph and therefore having positive Euler genus.

Put $Z=\bigcup_i V(P_i)$. Every connected nonplanar subgraph of $F$ with at most $r$ vertices meets $U\cup Z$, by maximality. Its connectedness then gives
\begin{align*}
 W_r(F)&\subseteq N_r^F(U)\cup N_r^F(Z),\\
 \left|N_r^F(Z)\right|&\leq |Z| B_D(r)\leq grB_D(r).
\end{align*}
Add $N_r^F(Z)$ to each bag of a decomposition for \eqref{eq:neigh}, and restrict the bags to $W_r(F)$. If the first neighborhood is empty, one bag containing $W_r(F)$ suffices. We obtain \eqref{eq:intrinsic} for finite $F$.

For infinite $G$, take any finite $S\subseteq W_r(G)$. For each $x\in S$, choose a witness $P_x$ containing $x.$ Let $F$ be the union of $G[S]$ and all the chosen witnesses. Then
\[
 F\in\C_{b,g},\ S\subseteq W_r(F),\
 \tw(G[S])\leq\tw(F[W_r(F)])\leq\Bigl(t(b+1)+1+gr\Bigr)B_D(r)-1.
\]
The right-hand side is independent of $S$. Treewidth compactness \cite{KT1990} now proves \eqref{eq:intrinsic}.
\end{proof}

\begin{proposition}\label{prop:factors}
Every locally countable Borel graph with components in $\C_{b,g}^{\omega}$ generates a sofic relation for every invariant $\sigma$-finite measure.
\end{proposition}
\begin{proof}
By the exhaustion lemma in Section~\ref{app:measured}, it suffices to assume bounded degree and probability measure. Let $G_x$ be the component of a vertex $x$. Set
\[
 X_r=\left\{x:\ x\in W_r(G_x)\right\},\ X_{\mathrm{np}}=\bigcup_{r\geq1}X_r.
\]
The sets $X_r$ are Borel because each witness containing $x$ can be found in its finite radius-$r$ ball. The set $X_{\mathrm{np}}$ is exactly the union of nonplanar components: every nonplanar component contains a finite nonplanar subgraph, and a path from any vertex to that subgraph gives a finite connected witness. Here we use the compactness characterization of planarity by finite subgraphs.

By Lemma~\ref{lem:intrinsic}, the graphs $\G[X_r]$ have bounded treewidth for each $r$, so their relations are treeable \cite[Theorem~1.4]{CPTT2025}, hence sofic \cite{EL2010}. Extend $\R_{\G[X_r]}$ by the identity on $X_{\mathrm{np}}\setminus X_r$, writing $\R_r$ for the extended relation. Since $X_r\uparrow X_{\mathrm{np}}$ and each connecting path is finite,
\[
 \R_r\subseteq\R_{r+1},\
 \bigcup_r\R_r=\R_{\G}|_{X_{\mathrm{np}}}.
\]
The increasing-union property yields soficity on $X_{\mathrm{np}}$. On the invariant complement the components are planar, so Ishikura's theorem \cite[Theorem~1.2]{Ishi2026}, proved in Theorem~\ref{thm:planarinput} below, applies after normalizing the restriction if it has positive measure. Null pieces may be omitted. Disjoint union of these two invariant pieces proves the result. The exhaustion lemma removes the degree and probability assumptions.
\end{proof}

\section{\bf Proofs of Theorems \ref{thm:measured} and \ref{thm:main}}\label{sec:main-proofs}
\begin{proof}[Proof of Theorem~\ref{thm:measured}]
Choose $h\geq2$ with $H\preccurlyeq K_h$. Then $H\not\preccurlyeq G$ implies $K_h\not\preccurlyeq G$. By Theorem~\ref{thm:finiteinput} of Appendix~\ref{app:structure}, there exist finite $b,g$ depending only on $h$ such that every finite $K_h$-minor-free graph belongs to $\CS(\C_{b,g})$. For every component $G$ of $\G$,
\[
 K_h\not\preccurlyeq G\ \Longrightarrow\ G\in\CS(\C_{b,g})^\omega.
\]
Lemma~\ref{lem:class} and Proposition~\ref{prop:factors} verify the two hypotheses of the transfer theorem for $\C=\C_{b,g}$. Theorem~\ref{thm:transfer} therefore yields soficity of $(X,\mu,\R_{\G})$.
\end{proof}

\begin{proof}[Proof of Theorem~\ref{thm:main}]
Fix a Polish space $\mathbb X$ and a unimodular $\mathbb X$-labelled network $(G,o,m)$ as in the theorem.
Conditional on $(G,o,m)$, give the vertices independent auxiliary labels $\xi_v$ uniform on $[0,1]$.
Integrating any transport on $(G,o,m,\xi)$ over $\xi$ gives a transport on $(G,o,m)$, so the augmented law is unimodular.

Let $\Omega$ be the space of augmented rooted isomorphism classes with distinct auxiliary labels and $H$-minor-free underlying graphs.
These conditions define an invariant Borel set, since a repeated label or a model of $H$ can be detected in a finite ball.
It has full measure by the hypothesis and the almost sure distinctness of countably many independent continuous labels.
Write $\mu$ for the augmented law on this standard Borel space.
Rerooting along edges defines a locally finite Borel graph $\G$ on $\Omega$.
For $x_v=(G,v,m,\xi)$, the map $v\mapsto x_v$ identifies $G$ with the component of $x_o$, since the auxiliary labels distinguish all vertices.
Applying the MTP to the indicator of the graph of any partial Borel bijection in $\R_{\G}$ shows that its domain and range have equal $\mu$-measure.
Thus Theorem~\ref{thm:measured} implies that $(\Omega,\mu,\R_{\G})$ is sofic.

Equip $\G$ with the Borel vertex and edge labels
\[
 c_V(x_v)=m(v),\ c_E(\{x_u,x_v\})=m(\{u,v\})\ \left(uv\in E(G)\right).
\]
Both labels are read from the unit ball at $x_v$, using $\xi_u$ at the root of $x_u$ to identify $u$.
For a root sampled from $\mu$, the labelled component thus has the law of $(G,o,m)$. Lemma~\ref{lem:localmodel} gives the required finite networks.
\end{proof}
\vskip 6mm

{\bf For completeness we give details of the results used in our proofs above.} The planar soficity theorem (in Appendix \ref{app:planar}) and the gluing argument (in Appendix \ref{app:models}) are due to Ishikura \cite{Ishi2026}. The structural formulation in terms of rooted grids (in Appendix \ref{app:structure}) is due to Thilikos and Wiederrecht \cite{TW2026}. The proofs below are adapted to the qualitative statements needed here. In particular we work with the incidence measure of Section~\ref{sec:assembly} and give a direct finite-model argument for the tree edges.

\appendix
\raggedbottom
\section{\bf Finite models and gluing along a tree}\label{app:models}

\begin{lemma}\label{lem:localmodel}
Let $\R$ be a pmp countable Borel equivalence relation. It is sofic if and only if for any finite list of partial bijections in $[[\R]]$, any finite Borel vertex coloring and any radius, the colored directed neighborhoods of the list can be approximated in distribution by those of partial permutations on a finite uniform space.

Particularly, let $\G$ be a locally finite Borel graph generating a sofic pmp relation $\R$ on $(Y,\nu)$, then for any Polish space $\mathbb X$ and any Borel $\mathbb X$-valued vertex and edge labels $c_V,c_E$ on $\G$, the labelled component of a root sampled from $\nu$ has a sofic rooted law.
\end{lemma}
\begin{proof}
Draw an arrow labeled $i$ from $x$ to $u_i x$ wherever defined, retaining loops and all labels. Use the underlying undirected distance and keep all arrows between displayed vertices. To read a ball of radius $r$, evaluate words of length at most $r+1$ in the maps and their inverses, including the empty word. Record domains, equalities of defined outputs and colors of outputs. For words $w,v$ the coincidence set is the fixed set of $v^{-1}w$ on its domain. An output color is tested by pulling back the corresponding color projection by $w$.

Include the words, intermediate products, inverse tests and all these set projections and their Boolean atoms in the microstate tests. For the fixed set $E$ of $u$ also test $u\id_E=\id_E$. This ensures that almost all points of the modeled $E$ are fixed, and the trace test for $u$ excludes any further positive proportion of fixed points. The projection estimates in Lemma~\ref{lem:perm} thus give the joint frequencies of all records, including failures of definition. They give the required neighborhood distribution. Conversely, the trace of a listed map and the error of each tested multiplication, including disagreement of domains, are read at radius two. Their approximations are the microstate tests.

For the last assertion, first suppose that the labels take values in a finite set $A$. Orient the edges of $\G$ by a Borel linear order. At each vertex number the outgoing and incoming edges separately in this order.
Grouping arrows by their outgoing rank at the source and incoming rank at the target partitions them into the graphs of countably many partial Borel bijections $u_i\in[[\R]]$.
For $a\in A$, put
\[
 D_{i,a}=\left\{y\in\dom u_i:\,c_E\left(\{y,u_i(y)\}\right)=a\right\},
 \ u_{i,a}=u_i|_{D_{i,a}}.
\]
Thus each edge occurs once, and its label can be read from the arrow label $(i,a)$.

For each $j$, apply the first assertion to $(u_{i,a})_{i\le j,\,a\in A}$ with vertex coloring $c_V$.
Choose a finite model with total variation error less than $1/j$ for the radius-$j$ colored directed ball law.
This is possible because the finite list bounds the degrees, so there are only finitely many such ball types.
Keep the vertex colors and replace each arrow labeled $(i,a)$ by an undirected edge labelled $a$.
Delete loops and retain the least label in a fixed order on $A$ if several arrows give the same edge.
This decoding preserves distances and commutes with taking induced rooted balls.
It therefore cannot increase the total variation error.
On the graphing it recovers exactly the labelled subgraph formed by the first $j$ parts.

For every fixed radius $r$, each ball in the full graphing contains only finitely many edges.
Once all these edges are retained, the truncated labelled $r$-ball agrees with the full one.
By dominated convergence and restriction from radius $j$ to $r$ for $j\ge r$, the finite models converge locally in law to the labelled graphing.

Finally, choose a dense sequence $(a_k)_{k\in\mathbb{N}}$ with respect to the compatible metric on $\mathbb X$.
Let $q_n$ send each label to a nearest point among $a_1,\ldots,a_n$, breaking ties by the least index.
Then $q_n$ is Borel and $q_n(a)\to a$ for every $a\in\mathbb X$.
Apply $q_n$ to both vertex and edge labels.
The resulting rooted laws are sofic by the finite case and converge to the original law, since each fixed ball has finitely many labels.
In a metric inducing labelled local weak convergence, choose a finite labelled network whose uniform-root law is within $1/n$ of the $n$th such law.
The triangle inequality gives the desired convergence.
\end{proof}

\begin{lemma}[Tree gluing {\cite[Lemmas~3.6 and 3.8]{Ishi2026}}]\label{lem:bridge}
Let $\Q$ be a sofic subrelation of a countable equivalence relation $\Pp$ preserving a $\sigma$-finite measure $\nu$ on $Y$. Suppose $\Pp$ is generated by $\Q$ and a Borel set of undirected edges called bridges. In each $\Pp$-class, collapsing the $\Q$-classes gives a tree, with exactly one bridge per tree edge and none internal to a class. Then $\Pp$ is sofic, and \eqref{eq:glue} holds.
\end{lemma}
\begin{proof}
Suppose firstly $\nu$ is a probability. Split the bridges into countably many Borel matchings as in Section~\ref{app:measured}, and orient each matching. Take countably many partial bijections generating $\Q$, obtained by decomposing its graph into partial injections. We first show that every finite list of these generators and matchings has finite colored neighborhood models.

Fix a finite list, a finite coloring and a radius $r\ge1$. Call the arrows from $\Q$ internal. Put $R=2r+3$. The type of a vertex is its rooted radius-$R$ ball for the full list with the original colors. As an additional color record its full radius-$(R+1)$ ball, which specifies both its type and the type of each neighbor. There are finitely many such colors. Apply Lemma~\ref{lem:localmodel} to the internal arrows alone with these additional colors, up to radius $R$. Take models of sizes $N\to\infty$ with errors tending to zero, repeating copies if necessary. Except at $o(N)$ vertices, the internal radius-$R$ ball with its additional colors occurs in the measured graph (note there are only finitely many possible balls).

For an oriented matching $m$ and types $i,j$, let $S_{mij}$ consist of vertices of type $i$ prescribing an outgoing $m$-arrow to type $j$, and $T_{mij}$ of vertices of type $j$ prescribing an incoming $m$-arrow from type $i$. In the measured graph $m$ maps the first set bijectively onto the second. Thus in the finite model both sizes are $\alpha_{mij}N+o(N)$ for the same limiting frequency $\alpha_{mij}$. Discard the requests of zero limiting frequency and trim the larger set of each remaining pair to the size of the smaller, before making any random choices. This affects $o(N)$ vertices. For each fixed $m$ all endpoint sets are disjoint, even when $i=j$, because a vertex has at most one role in that matching. Choose independent uniform bijections between the trimmed sets, one for each triple. Every nonempty pair now has size at least $\delta N$ for some fixed $\delta>0$ and all large $N$.

Explore from a uniform root. On entering an internal piece at $x$ with remaining radius $s$, inspect the internal ball of radius $s$ about $x$. For every vertex $z$ at internal distance $d\le s$, inspect the incident bridges, in both directions. Reuse every previously exposed pair. A fresh bridge leads to a new entry with remaining radius $s-d-1$ if $d<s$. For $d=s$ expose the partner only to check for edges within the displayed ball. Record even these last partners as entry points for the collision test. The degree bound and the strict decrease of the remaining radius bound the number of queries by a constant $M$ independent of $N$.

At a fresh query the partner, conditional on the exploration history, is uniform among the unused vertices on the opposite side of its pair. Stop if it lies within internal distance $2r+3$ of any earlier entry point, including the root. If $B$ bounds the size of an internal ball of that radius, the probability of any such collision is at most
\[
 \frac{M(M+1)B}{\delta N-M}=o(1).
\]
If there are no retained pairs the collision probability is zero. Separately, for every realization the radius-$(r+1)$ neighborhood of the exceptional and trimmed vertices has size $o(N)$ by bounded degree. Thus avoiding these vertices requires no conditioning of the random bijections.

On success, the inspected internal balls at distinct entries are disjoint with no internal edge between them. Each new bridge joins a fresh piece to its parent. The same description holds for the measured ball because each bridge is the only connection across its tree edge. In particular, a shortest path cannot leave a piece and return to it. At an entry the additional colors identify the internal ball and all its bridge requests. At $z$ the type prescribed for the partner agrees with the actual partner's recorded type, which determines the required ball of radius $s-d-1$. Induction on $s$, omitting the incoming bridge in each child, therefore identifies the explored ball with its prescribed type truncated to radius $r$. The boundary queries exclude extra edges between displayed vertices. The expected fraction of failed roots tends to zero. Choosing a realization with at most this fraction and using convergence of the recorded type frequencies gives the required models.

To pass from generators to arbitrary finite tests in $[[\Pp]]$, enumerate words in the generators and their inverses. Partition each tested domain by the first word realizing its map. Keep finitely many pieces per map, losing less than $\eta$ measure each, and include their membership indicators as colors. Let $\ell\ge1$ bound all retained word lengths. Evaluate the words on the indicated pieces of a finite model. Two distinct sources for the same image can be detected from either source by following its word and then the inverse of a candidate word and testing the resulting source color. Such collisions have frequency $o(1)$ by injectivity in the measured graph. Delete all colliding arrows of each map. Before deletion, traces and product errors of the piecewise words are read at radius $2\ell$. Deletion changes these frequencies by $o(1)$ since the number of words, and hence the number of preimages of any point, is bounded. Truncation in the measured graph costs at most $\eta$ per trace and $3\eta$ per product by Lemma~\ref{lem:perm}. Let $\eta$ tend to zero.

For general $\nu$, exhaust $Y$ by finite-measure sets $D_n$. On $D_n$ generate a relation from $\Q|_{D_n}$ and the bridges with both ends in $D_n$. The collapsed graph is a forest, so the probability argument applies after normalization. Extend by the identity outside $D_n$. The resulting relations increase to $\Pp$ because a connecting chain is finite. Apply Lemma~\ref{lem:perm}.

In \eqref{eq:glue}, take the least vertex of each finite nonempty adhesion in a fixed Borel order and join its two incidences. The endpoint coding in Section~\ref{sec:assembly} makes these bridges Borel. On collapsing the bags one recovers the decomposition tree. In particular the bridge graph is a forest. A reduced alternating circuit of nontrivial within-bag moves and bridge-forest paths would project to a closed walk in the tree. A reversal must occur between consecutive paths, forcing the intervening within-bag move to fix the unique bridge endpoint, a contradiction. This gives the free-product description as well. Finally a Borel section of $p$ identifies $\R_{\G}$ with a restriction of $\Pp$, with measure $\mu$ by \eqref{eq:incmeasure}.
\end{proof}

\section{\bf Planar graphings}\label{app:planar}

\begin{theorem}[Ishikura {\cite[Theorem~1.2]{Ishi2026}}]\label{thm:planarinput}
The relation of a locally finite Borel graph with planar components is sofic for every invariant probability measure.
\end{theorem}

We give a proof for completeness following Ishikura's use of nested tracks and coverings, and describe the tracks by the sectors at vertices of a cubic graph. We will use the Borel $2$-basis theorem \cite[Definition~3.5 and Theorem~3.6]{CGMT}: a locally finite Borel graph is measure-treeable if it has a Borel family of simple cycles generating the finite cycle space over $\mathbb F_2$ with each edge in at most two members. 

\begin{proof}
\emph{Reduction to a cubic graph with rotations.}
First decompose at cutvertices, then use the Tutte decomposition on the $2$-connected blocks, as in \cite[Examples~2.7 and 2.8]{Jardon2023} and \cite[Corollary~3.16]{Ishi2026}. More explicitly, at a cutvertex $v$ take the splits isolating one component of $G-v$ from the others, adding $v$ to both sides and suppressing duplicates. These give the usual blocks, bridges and possible singleton bags. In a $2$-connected block take the proper order-two separations nested with every proper order-two separation. The block and Tutte decomposition theorems give singleton or edge bags, cycles and $3$-connected torsos. The systems are Borel by the finite codes of Proposition~\ref{prop:decomp}. They are tight, since in a $2$-connected graph each component left by a separating pair has both vertices as neighbors. Hence the torsos are locally finite. They are planar: in a finite torso subgraph lift each missing edge separately through its outside region. Each adhesion contributes at most one such edge and different outside regions are disjoint. This realizes a subdivision in the original planar graph.

Apply Lemma~\ref{lem:bridge} at both stages, with the counting measure over the preceding space. The finite cases are treeable. It suffices to treat the $3$-connected torsos with their invariant $\sigma$-finite measure. By \cite[Proposition~5.5]{Jardon2023} pass to a two-sheeted Borel extension with a spherical rotation system, that is, cyclic orders induced on each component by some spherical embedding. The projection is an isomorphism on each component. Give the two points over a vertex equal conditional weights. Inner partial bijections lift uniquely within components, preserving products and fixed-set measures. On the inverse image of any finite-measure test set this proves descent of soficity. The extension measure is invariant since the transports between fibers permute the sheets.

Replace each vertex of degree $d\ge3$ by a $d$-cycle of ports in the specified order, joining the corresponding ports for each old edge. This is a simple cubic Borel graph $D$ with a spherical rotation system, as seen by making the replacements in disjoint small vertex disks. The measure counts ports over the preceding space. Choosing one port per vertex gives the old relation with its old measure by restriction. We will prove soficity for $D$ directly in $\sigma$-finite measure.

\medskip
\noindent\emph{Nested cycles.}
Work in one component of $D$. A sector is the gap between successive edges at a vertex. Form a graph on the sectors by joining the three sectors at a vertex in a triangle, and joining the two corresponding sectors along each side of every edge of $D$. The edges joining corresponding sectors will be called longitudinal. Correspondence is given by the rotation, reversing the view at the opposite endpoint. This connected locally finite graph uses no choice of an embedding. Consider the Boolean algebra of vertex sets with finite edge boundary cutting no longitudinal edge. It is closed under taking connected components, since each longitudinal pair stays together.

For such a set $H$, mark an edge of $D$ when its two sides have different membership in $H$. This is consistent at both ends. The boundary size is twice the number of marked edges, and at each vertex zero or two edges are marked. The marked edges thus form a finite disjoint union of simple cycles. Conversely a simple cycle gives such a cut by taking the sectors on one side of its Jordan curve in a realizing embedding. Finite symmetric differences give all finite even edge sets. The boundary determines the cut up to complement by connectedness. In particular a cut with both sides connected gives a single cycle, since the boundary of one cycle alone would otherwise be a proper nonempty subcut of a bond.

Use Chen's nested cut theorem in its relative form \cite[Theorem~9, equation~(8) and Remark~10]{ChenCuts}. It supplies nested connected and co-connected cuts generating the algebra at each boundary bound by Boolean operations within that bound. For a finite nested family orient the sides away from a fixed sector. They are laminar, so the indicator of any Boolean combination is a sum modulo two of their indicators and possibly the constant one: each atom is a member minus its maximal proper submembers, allowing the whole space as a member. Taking boundaries now gives linear generation by the corresponding cycles without increasing the length bound. Indeed, taking the mod-two difference of the two sector indicators across an edge is a linear operation.

Keep only those selected cycles not expressible as a finite mod-two sum of strictly shorter cycles of $D$. They still generate at every length bound, by induction on length. Each retained cycle is geodesic: a shortcut shorter than both arcs would split it modulo two into two shorter closed walks, each a sum of shorter simple cycles. For $n\ge3$ denote the retained cycles of length at most $n$ by $\mathcal L_n$. All these tests are Borel. Indeed, a cut up to complement is coded by its finite boundary, with sides recovered by parity along finite paths. Admissibility, connectedness and nesting are countable tests. In Chen's recursion at each boundary size one counts crossing cuts subject to the earlier nesting tests, then tests decompositions of smaller lexicographic rank by enumerating pairs of boundaries and both orientations. The shorter-cycle test enumerates finite lists within the component.

\medskip
\noindent\emph{The tree of pieces.}
Fix $n$ and attach a disk to $D$ along each member of $\mathcal L_n$, obtaining a locally finite complex $K$. We describe its pieces explicitly. Each sector pair is separated by only finitely many selected cuts: follow a finite path in the sector graph and use local finiteness and the length bound. Choose a base sector temporarily, and take the sides missing it. These form a laminar family. Each such side has only finitely many strict ancestors, since all of them separate a sector in it from the base. Make a tree $T$ with a node for the whole set and one for each such side, joining a side to its least strict ancestor. Send each sector to the smallest member containing it. Each tree edge now gives exactly its prescribed split. Changing the base just reroots this tree. Indeed cutting at an edge partitions the sectors according to its split. Rerooting at the position of another base sector therefore produces exactly the sides avoiding that sector, with the same immediate-containment rule. Two edges are adjacent exactly when no third split separates them, a test of inclusion among the sides. Sector positions are determined by their sides of all edges. These descriptions give Borel incidence tests from a vertex using countable searches, as in Section~\ref{sec:assembly}. A single-node tree is allowed.

For an edge $e$ of $D$ let $I_e$ be the tree path between the positions of its two side sectors, using either endpoint. For a vertex $v$ let $I_v$ be the subtree spanned by its three sector positions. Thus $I_v$ is the union of its incident edge paths. At node $t$ take the graph $D_t$ of vertices and edges whose subtrees contain $t$. For a tree edge $tu$ the common graph is exactly its cycle $C_{tu}$: an edge path crosses $tu$ precisely for an edge of this cycle, and the same vertex test follows from the union description. On either side of $tu$ the two unions of graphs therefore intersect in exactly $C_{tu}$. Each $D_t$ is connected. Split a path joining two of its vertices at every visit to a vertex of $D_t$. Each segment using edges outside $D_t$ has all its edge paths in a single component of $T-t$, since a change of component at an intermediate vertex would force its subtree to contain $t$. Each resulting excursion has endpoints on the corresponding adhesion cycle and can be replaced by an arc of it.

Let $K_t$ be $D_t$ with one disk for each incident tree edge attached along its cycle. The two copies of that disk are identified across the edge. This reconstructs $K$ because every graph cell has connected support in $T$. Each $K_t$ is planar in the following concrete sense. In a realizing sphere, for each incident cycle take the open Jordan side corresponding to the sectors away from $t$. No edge of $D_t$ enters this side, since an edge off the cycle on that side has both sector positions beyond the tree edge. Nor can a vertex of $D_t$ lie there. The open sides of distinct incident cycles are disjoint: neither boundary enters the other open side, and the sector sets on the two far sides are disjoint. Indeed if the open sides met, connectedness and avoidance of the other boundary would force one to contain the other, contrary to disjointness of the nonempty sector sets. Fill the cycles in these open sides. In particular an edge belongs to at most two incident disks, one on each side.

We use two consequences. First, $H_1(K_t;\mathbb F_2)$ injects into $H_1(K;\mathbb F_2)$, and $\pi_1(K_t)$ injects into $\pi_1(K)$ after choosing paths to basepoints. This follows on each finite subtree by successively adjoining pieces along a disk, by Mayer--Vietoris and van Kampen theorems. Every finite cellular chain or compact homotopy uses only finitely many cells and hence is covered by a finite subtree. Second, a simple closed polygon in $K_t$ that is zero in mod-two homology bounds a disk there. Subdivide first if it uses a chord of a filled disk. A finite bounding chain of faces in the sphere has constant parity on each Jordan side, with opposite parities across the polygon. Thus its closed support contains one entire closed Jordan side. This argument only needs the drawing of the finitely many participating faces.

\medskip
\noindent\emph{Short closed walks.}
Every closed walk of length at most $n$ in $D$ is null-homotopic in $K$. All such walks have zero mod-two class by the length-filtered generation above. Suppose there is a shortest noncontractible one $p$. It is a simple cycle by splitting at repeated vertices and removing backtracks. Assign each successive edge $e$ a node in $I_e$ and join consecutive assigned nodes by the unique tree paths, including the last to the first. These transitions lie in the subtree of the common vertex. Among shortest counterexamples and assignments minimize the total number of tree steps. If it is zero, $p$ lies in one piece and the two consequences just proved give a contradiction.

Otherwise choose a leaf $t$ of the finite traversed subtree with neighbor $u$. Between an arrival along $ut$ and the next departure along $tu$, the walk follows a segment $a$ in $D_t$ whose endpoints lie on $C_{tu}$. The segment is nonempty because transitions are geodesics in the tree, and proper because the other leaf also has an assigned edge. Its endpoints are distinct by simplicity. Replace $a$ by a shortest arc $b$ on $C_{tu}$ with the same endpoints. Geodesicity gives $|b|\le |a|$. Assign $b$ to $u$ and shorten the two transitions. The new walk is contractible by minimality of length and then of the tree-step count. Hence $ab^{-1}$ is zero in mod-two homology in $K$, and therefore in $K_t$. Replace $b$ by a chord through the interior of the incident disk. The result is a simple closed polygon, since $a$ is simple and stays in the graph. It bounds a disk by the preceding paragraph. Thus $a$ and $b$ are homotopic relative to their endpoints, contradicting the choice of $p$.

\medskip
\noindent\emph{Covering pieces.}
Take the universal cover $\widetilde K$ componentwise, and let $\widetilde D$ be the preimage of the graph. The components over each $K_t$ are universal covers by the fundamental group injection. They are joined along lifts of the adhesion disks in a tree. To see this, use a node for each lifted piece and an edge for each lifted adhesion disk between its two corresponding pieces. This graph is connected by lifting paths and using connected cell supports. If it contained a simple circuit, one could traverse it by crossing the corresponding edge disks and joining successive crossing points inside the lifted pieces. To justify this argument even when disks meet along their boundaries, replace each disk identification downstairs by a cylinder on the disk, glued at the two ends. Collapsing these cylinders induces an isomorphism on fundamental groups: on finite subtrees this follows by van Kampen theorem for gluings along subcomplexes, and loops and homotopies downstairs use finite subtrees. Thus the universal cover of the cylinder version collapses to the indicated covering, with the same incidence graph. Projection of the cylinder version upstairs onto this graph would send the loop just constructed to the circuit, impossible in a simply connected space. This proves the assertion. The lifted graph parts are connected, as attaching disks does not connect components.

Each lifted piece has a $2$-basis on its graph: the lifted disk boundaries are simple, meet each edge at most twice in total, and generate by vanishing first homology of the simply connected piece. The family is Borel in the realization below. On the incidence space of lifted graph pieces, apply the Borel $2$-basis theorem with a probability measure equivalent to the incidence measure when nonzero. The within-piece relation is therefore treeable modulo null sets. Adding one bridge for each lifted disk at a chosen boundary vertex joins the treeings into a treeing, since the incidence graph on pieces is a tree. Saturations of null sets under the counting amplification are null. Restrict to one incidence per vertex as in Section~\ref{app:measured}. This proves measured treeability of the relation of the covering graph.

\medskip
\noindent\emph{Measured realization and approximation.}
Here are details ensuring that no choice of component representatives enters this construction. Write $m$ for the invariant measure on the vertices of $D$. At $x$ enumerate the countable set $P_x$ of homotopy classes in $K$ of finite edge paths starting at $x$, with endpoints fixed. Equivalence is a Borel test by enumeration of finite sequences of backtrack moves and face-boundary moves, which generate edge-path homotopy by van Kampen theorem. Keep the first representative in an enumeration based at $x$. Equip $[0,1]^{P_x}$ with product Lebesgue measure and integrate over $m$. This is a standard Borel bundle by the enumeration. A path $p:x\to y$ transports labels $\lambda$ to $\lambda_p(q)=\lambda(pq)$ for $q\in P_y$, with paths here written in traversal order. This permutes coordinates bijectively. Moving along edges defines the covering graph with invariant measure, by partitioning the base edges into partial injections. On the invariant conull set of injective labels two paths from the same point give the same lifted endpoint exactly when their classes agree, as seen at the empty path. Thus its components are precisely the graphs of the universal covers above.

For the incidence coding, pull back each vertex and edge support from $T$. At a fixed base node, lifted pieces are distinguished by connectivity using only edges carrying that node, a finite-path test. A disk lift is enumerated by lifting its finite boundary, identifying cyclic shifts and reversal. All these tests can be made from a lifted vertex by enumeration in its component with the split codes above. In particular no quotient by the relation of belonging to the same piece is required. Each vertex has finitely many incidences since its sector subtree is finite. Counting over the lifted measure gives the invariant $\sigma$-finite incidence measure used above.

Finally let $A$ have finite positive $m$-measure and normalize on $A$ and its inverse image. For any finite list of tests of the restricted relation choose Borel paths in $D$ realizing each map, by enumeration. Lifting gives partial bijections between whole fibers and preserves their domain measures. A fixed point downstairs is fixed upstairs whenever the corresponding loop has length at most $n$. For a tested multiplication, the two lifts agree whenever the two paths for its factors followed by the reversed path for their product have total length at most $n$. Undefined inputs agree automatically. Here the paths may leave the test set, since we restrict the covering relation only after lifting. The exceptional measures tend to zero since the finitely many chosen path lengths are finite almost everywhere and independent of $n$. The lifted relation is sofic by treeability. Taking its microstates for these lifts gives the required tests downstairs, with the additional multiplication errors controlled by the distance estimates in Lemma~\ref{lem:perm}. This proves the theorem.
\end{proof}

Combining Theorem~\ref{thm:planarinput} with the rerooting construction of Section~\ref{sec:main-proofs} and Lemma~\ref{lem:localmodel} gives the rooted version \cite[Theorem~1.1]{Ishi2026}.

\section{\bf The finite structural input}\label{app:structure}

\begin{theorem}[Thilikos--Wiederrecht {\cite[Theorem~1.1]{TW2026}}, qualitative form]\label{thm:finiteinput}
For any $h\ge 2,$ there are nonnegative integers $b,g$ such that any finite graph excluding $K_h$ as a minor belongs to $\CS(\C_{b,g})$.
\end{theorem}

\begin{proof}
For completeness we derive the asserted existence of bounds from the Robertson--Seymour structure theorem in the torso formulation of \cite[Theorem~19]{DMW}. The idea of taking the apices and vortices as a rooted-grid modulator is due to \cite{TW2026}. We give a contraction argument that keeps the boundary vertices distinct.

There is a common $k\ge 2$, depending only on $h$, such that every torso $F$ in the supplied decomposition has the following description. After deletion of a set $A$ of at most $k$ apices, it is the union of a graph $F_0$ embedded in Euler genus at most $k$ and at most $k$ pairwise vertex-disjoint vortices $F_i$, $1\le i\le p$. Vortex $F_i$ meets $F_0$ precisely in a facial cycle's vertex set $S_i=V(C_i)$, the cycles being pairwise vertex-disjoint. There are bags $B^i_x$ indexed by $x\in S_i$, each containing $x$ and having size at most $k+1$. These bags cover the vertices and edges of $F_i$, and the indices containing any given vertex induce a connected subgraph of $C_i$. Use the conventions of \cite[Section~5]{DMW}. Put
\[
 S=\bigcup_i S_i,\ U_0=\bigcup_i V(F_i),\ U=A\cup U_0 .
\]
Certainly $F-U$ embeds in the same surface.

Suppose first that $\Grid_m$ has a $U_0$-rooted model in $F-A$. Then $p\ge1$. For each branch set $M$, every component of $F_0[M\cap V(F_0)]$ meets $S$. Indeed, a component missing $S$ has no vertex incident to a vortex edge and no edge to the rest of $M$ in $F_0$. It would be all of $M$, contrary to rootedness. In each component grow a spanning forest with exactly one root per vertex of $S$ in the component, for example by decreasing distance to the set of roots. Contract its trees to the roots. Do this separately for all branch sets and leave unused society vertices, that is, vertices of $S$ outside the model, as singletons. Delete the remaining unused vertices of $F_0$.

The resulting embedded graph $L$ has vertex set $S$. All the cycles $C_i$ remain, since no two of their vertices have been identified. To keep track of the faces, insert a hub into each facial disk joined to all vertices of its cycle \emph{before} contracting the forest. The hubs and spokes are untouched, so the resulting graph $L^+$ still embeds in Euler genus at most $k$. Loops and redundant copies of edges may be discarded, retaining the cycle edges. Moreover
\[
  \Grid_m\preccurlyeq L\cup\bigcup_i F_i .
\]
Indeed, each contracted tree lies in a single branch set and contains exactly one vertex of $S$. Thus distinct branch sets have disjoint images, and every vertex of $U_0$ in the model survives. The images remain connected, and an edge between two branch sets still joins their images.

Each component of $L^+$ has diameter at most $3p+2$. Every vertex is within one step of a hub and the auxiliary graph of hubs in the component, joining two when their cycles are joined by an edge of $L$, is connected. Each such step costs at most three edges. By the layered treewidth bound \cite[Theorem~12]{DMW}, an embedded graph of Euler genus at most $k$ has a tree decomposition meeting each layer in at most $2k+3$ vertices, for a layering in which adjacent vertices differ by at most one layer. The layer indices on a connected graph span at most its diameter. Thus $L$ has a tree decomposition with bags of size at most
\[
 d=(2k+3)(3k+3),
\]
by deleting hubs and joining component decompositions arbitrarily.

In every bag replace each $x\in S_i$ by $B^i_x$. All old edges are still covered since $x\in B^i_x$, and all vortex edges are now covered. For a vortex vertex the subtrees of bags corresponding to its indices have connected union: consecutive indices are adjacent on $C_i$ and hence occur together in a bag. No vertex belongs to two vortices. This proves the running-intersection property with new bag size at most $(k+1)d$. Consequently $m\le (k+1)d$. Indeed in any tree decomposition of a grid the subtrees meeting a row together with a column pairwise intersect, so some bag meets every such cross by the subtree Helly property. Fewer than $m$ vertices miss both a row and a column. Use also minor monotonicity of treewidth.

Finally, in a $U$-rooted model of order $q$ in $F$, at most $|A|$ branch sets meet $A$. If $q>|A|$, exclude the rows and columns containing those positions from the choice of grid lines. Select $q-|A|$ remaining rows and as many remaining columns. Along each selected line join consecutive selected intersections, using all intermediate positions on that line. No position used meets $A$. Orient the horizontal paths to the right and the vertical paths downwards. For each path add the original branch sets at its internal positions to the branch set at its initial intersection. The paths have pairwise disjoint interiors containing no selected intersection, so the enlarged sets remain disjoint. They are connected by the model edges along the paths, and the last edge of each path supplies the required adjacency. Each selected intersection already meets $U_0$. We obtain a $U_0$-rooted grid model of order $q-|A|$ in $F-A$. If $p=0$ no such positive order is possible. In all cases we may take $b=k+(k+1)d$ and $g=k$ for every torso, proving the theorem.
\end{proof}

\end{document}